\documentclass[10pt,reqno]{amsart}
\usepackage[letterpaper,margin=0.85in]{geometry}
\usepackage[T1]{fontenc}
\usepackage{amsmath,amssymb,amsthm,mathtools,color}
\usepackage{enumitem}
\usepackage{needspace}
\usepackage{microtype}
\usepackage[hidelinks]{hyperref}
\hypersetup{pdftitle={The tight bound of vertex degree sums for rainbow matchings in 3-uniform hypergraphs},pdfauthor={Haorui Liu, Hongliang Lu, Mei Lu, Yi Zhang}}
\allowdisplaybreaks[2]
\newtheorem{theorem}{Theorem}
\newtheorem{lemma}[theorem]{Lemma}
\newtheorem{corollary}[theorem]{Corollary}
\newtheorem{observation}[theorem]{Observation}
\theoremstyle{definition}
\newtheorem{problem}[theorem]{Problem}
\newtheorem{definition}[theorem]{Definition}
\newcommand{\F}{\mathcal F}
\newcommand{\N}{\mathbb N}
\newcommand{\Z}{\mathbb Z}
\newcommand{\eps}{\epsilon}
\newcommand{\dd}{\deg}
\newcommand{\Prob}{\mathbb P}
\newcommand{\Exp}{\mathbb E}
\setlist[enumerate,1]{label=(\arabic*),leftmargin=2.3em,itemsep=2pt,topsep=4pt}
\title{The tight bound of vertex degree sums for rainbow matchings in 3-uniform hypergraphs}
\author{Haorui Liu}
\address{Department of Mathematical Sciences, Tsinghua University, Beijing, 100084}
\email{lhr22@mails.tsinghua.edu.cn}
\author{Hongliang Lu}
\address{School of Mathematics and Statistics, Xi'an Jiaotong University, Xi'an, Shaanxi 710049, China}
\email{luhongliang@mail.xjtu.edu.cn}
\author{Mei Lu}
\address{Department of Mathematical Sciences, Tsinghua University, Beijing, 100084}
\email{lumei@tsinghua.edu.cn}
\thanks{Mei Lu was supported by the National Natural Science Foundation of China under Grant No.\ 12171272. Yi Zhang is supported by Fundamental Research Funds for the Central Universities and Innovation Foundation of BUPT for Youth under Grant No.\ 2023RC49 and National Natural Science Foundation of China under Grant Nos.\ 11901048 and 12071002.}
\author{Yi Zhang}
\address{School of Science, Beijing University of Posts and Telecommunications, Beijing, 100876}
\email{shouwangmm@sina.com}
\date{September 21, 2026}
\keywords{Matchings; Rainbow matchings; Uniform hypergraphs; Dirac's theorem; Ore's condition}
\begin{document}
\begin{abstract}
Let $n$ be a sufficiently large integer divisible by $3$, and let $F_1,F_2,\ldots,F_{n/3}$ be $3$-uniform hypergraphs on a common set of $n$ vertices, each with no isolated vertices. Suppose that, for every $i\in[n/3]$,
\[
\dd_{F_i}(u)+\dd_{F_i}(v)>\frac23n^2-\frac83n+2
\]
for any two distinct vertices $u$ and $v$ contained in an edge of $F_i$. Then there exist pairwise disjoint edges $e_i\in E(F_i)$, $i\in[n/3]$, forming a rainbow perfect matching. The degree-sum bound is best possible. Our result extends the perfect matching theorem of Zhang, Zhao and Lu [Electron.\ J.\ Combin.\ 25(3) (2018), P3.45] to the rainbow setting.

\end{abstract}
\maketitle

\section{Introduction}
A $k$-uniform hypergraph (in short, $k$-graph) $H$ is a pair $(V,E)$, where $V=V(H)$ is a finite set of vertices and $E=E(H)$ is a family of $k$-element subsets of $V$. A matching of size $s$ in $H$ is a family of $s$ pairwise disjoint edges of $H$. If a matching covers all the vertices of $H$, then we call it a perfect matching. A set $J\subseteq V(H)$ is independent if it contains no edge of $H$. Given a set $S\subseteq V$, the degree $\dd_H(S)$ of $S$ is the number of edges of $H$ that contain $S$. We write $\dd(S)$ when $H$ is clear from the context. If $S=\{u\}$, then we write $\dd(u)$ instead of $\dd(S)$. Let $\delta_\ell(H)=\min\{\dd_H(S):S\subseteq V(H),\ |S|=\ell\}$. We write $\delta(H)=\delta_1(H)$, $\Delta_2(H)=\max\{\dd_H(S):S\in\binom{V(H)}2\}$, and $e(H)=|E(H)|$. For $u\in V(H)$, let
\[
N_H(u):=\{e\subseteq V(H)\setminus\{u\}:e\cup\{u\}\in E(H)\}.
\]
When there is no confusion, we also view $N_H(u)$ as a hypergraph with vertex set $V(H)\setminus\{u\}$ and edge set $N_H(u)$. We use $[t]=\{1,\ldots,t\}$ for a positive integer $t$, and $V(M)=\bigcup_{e\in M}e$ for a matching $M$. For $A\subseteq V(H)$, let $H[A]$ denote the subgraph induced by $A$, and write $H-A=H[V(H)\setminus A]$.

Given integers $1\le\ell<k\le n$ such that $k$ divides $n$, let $m_\ell(k,n)$ denote the smallest integer $m$ such that every $k$-graph $H$ on $n$ vertices with $\delta_\ell(H)\ge m$ contains a perfect matching. In recent years, the problem of determining $m_\ell(k,n)$ has received much attention (see \cite{r2,r10,r11,r16,r17,r18,r19,r27,r29,r31,r32,r33,r35,r36,r37}). In a recent preprint, Han, Lu, Wang and Yuan \cite{han2026} determine $m_l(k,n)$   for all fixed $k\ge3$ and $1\le\ell\le k-1$, and all sufficiently large \(n\) divisible by \(k\). A well-known result of Ore \cite{r28} extended Dirac's theorem by determining the smallest degree sum of two nonadjacent vertices that guarantees a Hamilton cycle in graphs. Ore-type results for hypergraphs have witnessed considerable progress in recent years (see \cite{r34,r38,r39,r40,r41,r42,r43,r44,r45}). In particular, Zhang, Zhao and Lu \cite{r44} determined the precise Ore-type degree condition for perfect matchings in $3$-graphs, which serves as the starting point of our investigation.

In a hypergraph, two distinct vertices are adjacent if there exists an edge containing both of them. The following are three possible ways of defining the minimum degree sum of a $3$-graph $H$. Let
\begin{align*}
\sigma_2(H)&=\min\{\dd(u)+\dd(v):u,v\in V(H)\text{ are distinct and adjacent}\},\\
\sigma'_2(H)&=\min\{\dd(u)+\dd(v):u,v\in V(H)\text{ are distinct}\},\\
\sigma''_2(H)&=\min\{\dd(u)+\dd(v):u,v\in V(H)\text{ are distinct and nonadjacent}\}.
\end{align*}
The parameter $\sigma'_2$ is closely related to the Dirac threshold $m_1(3,n)$---Zhang, Zhao and Lu \cite{r44} stated that, following the approach used in \cite{r19}, they can prove that when $n$ is divisible by $3$ and sufficiently large, every $3$-graph $H$ on $n$ vertices with
\[
\sigma'_2(H)\ge 2\left(\binom{n-1}{2}-\binom{2n/3}{2}\right)+1
\]
contains a perfect matching. On the other hand, a degree-sum condition imposed only on nonadjacent pairs cannot guarantee a perfect matching. Indeed, let $n\ge6$ be divisible by $3$, and let $H$ be the $3$-graph on $n$ vertices whose edges are all triples containing a fixed vertex. Every pair of distinct vertices is adjacent, so any such condition is vacuously satisfied. However, all edges of $H$ contain the fixed vertex, so $H$ contains no two disjoint edges and hence no perfect matching.

Let us define potential extremal $3$-graphs for the matching problem. For positive integers $n,s$ with $n\ge3s$ and an integer $1\le\ell\le3$, let $H^\ell_{n,s}$ denote the $3$-graph of order $n$, whose vertex set is divided into two sets $S$ and $T$ of sizes $n-s\ell+1$ and $s\ell-1$, respectively, and whose edge set consists of all triples with at least $\ell$ vertices in $T$. A well-known conjecture of Erd\H{o}s \cite{r5} asserts that among all $3$-graphs on $n$ vertices without a matching of size $s$, the maximum number of edges is attained by at least one of $H^1_{n,s}$ and $H^3_{n,s}$. ~\L{}uczak and Mieczkowska~\cite{luczak-mieczkowska} proved this
conjecture for sufficiently large $n$, and Frankl~\cite{r6}
subsequently established it for the full range of admissible parameters.  On the other hand,
K\"uhn, Osthus and Treglown~\cite{r19} proved that,
for sufficiently large $n$, $H^1_{n,s}$ maximizes the minimum vertex
degree among all $3$-graphs on $n$ vertices with matching number less
than $s$. The exact minimum vertex-degree threshold for perfect
matchings in sufficiently large $3$-graphs was also determined
independently by Khan~\cite{r16}.

For the degree-sum condition, Zhang, Zhao and Lu \cite{r44} established the following theorem.

\begin{theorem}[\cite{r44}]\label{thm:ordinary}
There exists $n_0\in\N$ such that the following holds for all integers $n\ge n_0$ that are divisible by $3$. Let $H$ be a $3$-graph of order $n$ without isolated vertices. If
\[
\sigma_2(H)>\sigma_2(H^2_{n,n/3})=\frac23n^2-\frac83n+2,
\]
then $H$ contains a perfect matching.
\end{theorem}

Let $\F=\{F_1,\ldots,F_t\}$ be an indexed family of hypergraphs, in which repetitions are allowed. A set of $t$ pairwise disjoint edges, one from each $F_i$, is called a rainbow matching for $\F$. In this case, we also say that $\F$ or $\{F_1,\ldots,F_t\}$ admits a rainbow matching.

Aharoni and Howard (see \cite{cheng2023}), and independently Huang, Loh and Sudakov \cite{r12}, proposed a conjecture extending the Erd\H{o}s matching conjecture to the rainbow setting: let $t$ be a positive integer,  $n\ge kt$, and $\F=\{F_1,\ldots,F_t\}$ be a family of $k$-graphs on $[n]$. If
\[
e(F_i)>\max\left\{\binom{kt-1}{k},\binom nk-\binom{n-t+1}{k}\right\}
\]
for each $i$, then $\F$ admits a rainbow matching. Significant progress has been made on this conjecture. Huang, Loh and Sudakov \cite{r12} proved the conjecture for $n>3k^2t$. Frankl and Kupavskii \cite{r7} improved the bound to $n\ge12tk\log(e^2t)$. Using the sharp-threshold methods developed in \cite{r13}, Keevash, Lifshitz, Long and Minzer \cite{r14} established the conjecture for $n>Ckt$ with an absolute constant $C$. Lu, Wang and Yu \cite{r24} proved the conjecture for $n>2kt$, with $k$ fixed and $t$ sufficiently large in terms of $k$. Kupavskii \cite{r20} provided concrete parameter dependencies by showing that the conjecture holds for $n>3ekt$ when $t-1>10^7$. In a parallel development, Lu and Wang \cite{r22} determined the vertex degree threshold for rainbow perfect matchings in $3$-partite $3$-uniform hypergraphs, generalizing earlier work of Lo and Markstr\"om. Moreover, Lu, Wang and Yu \cite{r23} determined the $(k-1)$-degree threshold for rainbow perfect matchings in general $k$-uniform hypergraphs, thereby extending the classical result of R\"odl, Ruci\'nski and Szemer\'edi on perfect matchings to the rainbow setting. Bowtell and Mycroft \cite{r4} studied matchings in multipartite hypergraphs and answered a question of Han, Zang and Zhao, with their proof relying on a study of rainbow matchings under combined degree and multiplicity conditions.

Lu, Yu and Yuan \cite{r26} proved that a family $\F=\{F_1,\ldots,F_{n/3}\}$ of $3$-graphs on $n$ vertices admits a rainbow matching for sufficiently large $n$ whenever $\delta_1(F_i)>\binom{n-1}{2}-\binom{2n/3}{2}$ for each $i\in[n/3]$. This result was subsequently extended to $4$-graphs by Lu, Wang and Yu \cite{r25}. More generally, Cheng, Han, Wang and Wang \cite{cheng2023} proved that asymptotic minimum $\ell$-degree thresholds for perfect matchings also suffice for rainbow perfect matchings in $k$-uniform hypergraph systems. It is therefore natural to ask whether the exact rainbow version of Theorem~\ref{thm:ordinary} holds. This leads to the following problem.

\begin{problem}\label{prob:rainbow}
Does there exist $n_0\in\N$ such that for all integers $n\ge n_0$ divisible by $3$, the following holds? Let $\F=\{F_1,\ldots,F_{n/3}\}$ be a family of $n$-vertex $3$-graphs without isolated vertices on the same vertex set. If $\sigma_2(F_i)>\sigma_2(H^2_{n,n/3})=\frac23n^2-\frac83n+2$ for $i\in[n/3]$, does $\F$ admit a rainbow matching?
\end{problem}

Note that the family of $n/3$ copies of $H^2_{n,n/3}$ admits no rainbow matching. Thus, the bound on $\sigma_2$ in Problem~\ref{prob:rainbow} is sharp. As a first step toward resolving this problem, Liu, Lu, Wang and Zhang \cite{r21} established the following asymptotic version.

\begin{theorem}[\cite{r21}]\label{thm:asymptotic}
For any $\delta>0$, there exists $n_0\in\N$ such that the following holds for all integers $n\ge n_0$ that are divisible by $3$. Let $\F=\{F_1,\ldots,F_{n/3}\}$ be a family of $n$-vertex $3$-graphs without isolated vertices on the same vertex set. If $\sigma_2(F_i)>(\frac23+\delta)n^2$ for $i\in[n/3]$, then $\F$ admits a rainbow matching.
\end{theorem}

In this paper, we prove the following theorem, which completely resolves Problem~\ref{prob:rainbow} in the affirmative.

\begin{theorem}\label{thm:main}
There exists $n_0\in\N$ such that the following holds for all integers $n\ge n_0$ that are divisible by $3$. Let $\F=\{F_1,\ldots,F_{n/3}\}$ be a family of $n$-vertex $3$-graphs without isolated vertices on the same vertex set. If $\sigma_2(F_i)>\frac23n^2-\frac83n+2$ for $i\in[n/3]$, then $\F$ admits a rainbow matching.
\end{theorem}

To prove Theorem~\ref{thm:main}, we convert this rainbow perfect matching problem to a perfect matching problem for a special class of hypergraphs. For any integer $k\ge2$, a $k$-graph $H$ is $(1,k-1)$-partite if there exists a partition of $V(H)$ into sets $V_1,V_2$ (called partition classes) such that for any $e\in E(H)$, $|e\cap V_1|=1$ and $|e\cap V_2|=k-1$. A $(1,k-1)$-partite $k$-graph with partition classes $V_1,V_2$ is balanced if $(k-1)|V_1|=|V_2|$. Further, a vertex set $S\subseteq V(H)$ is balanced if $(k-1)|S\cap V_1|=|S\cap V_2|$.

Let $n\in3\Z$, and let $P$ and $Q$ be disjoint sets such that $|P|=n$ and $|Q|=n/3$. Write $Q=\{u_1,\ldots,u_{n/3}\}$ and $P=\{v_1,\ldots,v_n\}$. Let $\F=\{F_1,\ldots,F_{n/3}\}$ be a family of $3$-graphs on the same vertex set $P$. We use $H_{1,3}(\F)$ to represent the balanced $(1,3)$-partite $4$-graph with partition classes $Q,P$ and edge set $\bigcup_{i=1}^{n/3}\mathcal E_i$, where $\mathcal E_i=\{e\cup\{u_i\}:e\in E(F_i)\}$ for $i\in[n/3]$. Thus  $|V(H_{1,3}(\F))|=4n/3$.
For any partition $P=U\cup W$, let $H_3(U,W)$ be the $3$-graph on $P$ with
\[
E(H_3(U,W))=\left\{e\in\binom P3:|e\cap W|\ge2\right\}.
\]
In particular, if $|U|=n/3+1$ and $|W|=2n/3-1$, then $H_3(U,W)$ is a copy of $H^2_{n,n/3}$: $U$ and $W$ correspond to $S$ and $T$, respectively, in the definition of $H^\ell_{n,s}$ with $\ell=2$ and $s=n/3$.
For any partition $P=U\cup W$, let $H_4(Q,U,W)$ denote the $4$-graph with vertex set $Q\cup P$ and edge set
\[
E(H_4(Q,U,W))=\{\{u\}\cup e:u\in Q,\ e\in E(H_3(U,W))\}.
\]
We call $H_4(Q,U,W)$ a \emph{balanced template} when $|U|=|Q|=n/3$ and $|W|=2n/3$. In this case, both $H_3(U,W)$ and $H_4(Q,U,W)$ contain perfect matchings. In contrast, $H^2_{n,n/3}$ has no perfect matching and gives the sharpness example for the degree-sum bound. The balanced graphs $H_4(Q,U,W)$ will serve as the comparison templates in the extremal and non-extremal cases below. Both $H_3(U,W)$ and $H_4(Q,U,W)$ are defined for every partition $P=U\cup W$; the balance condition is imposed only when stated.

\begin{observation}\label{obs:equivalence}
$H_{1,3}(\F)$ and $\F=\{F_1,\ldots,F_{n/3}\}$ satisfy the following.
\begin{enumerate}
\item $E(F_i)=N_{H_{1,3}(\F)}(u_i)$ and $\dd_{H_{1,3}(\F)}(\{u_i,v\})=\dd_{F_i}(v)$ for $i\in[n/3]$ and $v\in P$. Moreover, $\F$ admits a rainbow matching if and only if $H_{1,3}(\F)$ has a perfect matching.
\item For any $u_i\in Q$ and distinct $v_j,v_k\in P$, $v_j$ and $v_k$ are adjacent in $F_i$ if and only if $\dd_{H_{1,3}(\F)}(\{u_i,v_j,v_k\})>0$.
\item For any $u_i\in Q$ and $v_j\in P$, $v_j$ is an isolated vertex in $F_i$ if and only if $v_j$ is not adjacent to $u_i$ in $H_{1,3}(\F)$.
\end{enumerate}
\end{observation}

The above observation establishes a fundamental correspondence between rainbow matchings in the original family $\F$ and ordinary perfect matchings in the auxiliary $(1,3)$-partite $4$-graph $H_{1,3}(\F)$. Consequently, Theorem~\ref{thm:main} is an immediate consequence of the following result.

\begin{theorem}\label{thm:auxiliary}
There exists $n_0\in\N$ such that for all integers $n\ge n_0$ divisible by $3$ the following holds. Let $H$ be a $(1,3)$-partite $4$-graph with partition classes $Q$ and $P$, where $|P|=n$ and $|Q|=n/3$. Suppose that every vertex in $Q$ is adjacent to every vertex in $P$ in $H$. Additionally, for any $u\in Q$ and distinct $v,v'\in P$ with $\dd_H(\{u,v,v'\})>0$, we have
\[
\dd_H(\{u,v\})+\dd_H(\{u,v'\})>\frac23n^2-\frac83n+2.
\]
Then $H$ admits a perfect matching.
\end{theorem}

Given $\eps>0$ and two $(1,3)$-partite $4$-graphs $H$ and $T$ with the same partition classes $Q,P$, where $|P|=n$, we say that $H$ is $\eps$-close to $T$ if $|E(T)\setminus E(H)|<\eps n^4$. Only edges belonging to $T$ but absent from $H$ are counted.
To prove Theorem~\ref{thm:auxiliary}, we distinguish two cases. In the \emph{extremal case}, $H$ is $\eps$-close to $H_4(Q,U,W)$ for some partition $P=U\cup W$ with $|U|=|W|/2=n/3$. In the \emph{non-extremal case}, $H$ is not $\eps$-close to $H_4(Q,U,W)$ for any such partition.

The remainder of this paper is organized as follows. In Section~2, we collect several useful tools that will be employed throughout the proof. In Section~3, we establish Theorem~\ref{thm:auxiliary} for the case where $H$ is close to a balanced template. In Section~4, we prove the fractional matching results needed in the non-extremal case and use them to obtain an almost perfect matching. Finally, in Section~5, we combine these results with an absorbing matching to complete the proof of Theorem~\ref{thm:main}.
The following hierarchy of constants will be used throughout:
\[
0<a\ll\sigma\ll\rho'\ll\rho\ll\theta\ll\eps\ll\lambda=10^{-4}.
\]
As usual, the hierarchy of constants means that each constant is chosen sufficiently small in terms of those to its right, and $n$ is chosen sufficiently large in terms of all these constants.

\section{Preliminaries}
 For a real number $x$ and a nonnegative integer $r$, we define the generalized binomial coefficient by
\[
\binom{x}{r}=\frac{x(x-1)\cdots(x-r+1)}{r!},
\]
where an empty product is taken to be $1$. In particular, $\binom{x}{0}=1$.

We first recall a Chernoff bound, which will be used in the proof of Lemma~\ref{lem:rounding} to control vertex degrees and the degrees of pairs of vertices.
\begin{lemma}[Chernoff bound \cite{r3}]\label{lem:chernoff}
Suppose $X_1,\ldots,X_n$ are independent random variables taking values in $\{0,1\}$. Let $X$ denote their sum and $\mu=\Exp X$. Then for any $0<\eta<1$,
\[
\Prob[X\ge(1+\eta)\mu]\le e^{-\eta^2\mu/3}
\quad\text{and}\quad
\Prob[X\le(1-\eta)\mu]\le e^{-\eta^2\mu/2},
\]
and for any $\eta\ge1$, $\Prob[X\ge(1+\eta)\mu]\le e^{-\eta\mu/3}$.
\end{lemma}

The following result of Wang and Zhang describes the structure of a $3$-graph with large adjacent degree sums and no perfect matching. We will apply it to a link hypergraph in the proof of Lemma~\ref{lem:fractional}.
\begin{theorem}[\cite{r38}]\label{thm:stability}
For all $\gamma>0$, there exists $n_0\in\N$ such that the following holds for any integer $n\ge n_0$ divisible by $3$. Let $H$ be a $3$-graph of order $n$ without isolated vertices. If $\sigma_2(H)>(\frac35+\gamma)n^2$, then $H$ contains a perfect matching if and only if $H$ is not a subgraph of a copy of $H^2_{n,n/3}$.
\end{theorem}

We next introduce the fractional matching notation needed below. A fractional matching in a hypergraph $H$ is a function $f:E(H)\to[0,1]$ such that
\[
\sum_{\substack{e\in E(H)\\v\in e}}f(e)\le1\qquad\text{for every }v\in V(H).
\]
The size of $f$ is $\sum_{e\in E(H)}f(e)$. The fractional matching number $\nu^*(H)$ is the maximum size of a fractional matching in $H$. A fractional matching is perfect if equality holds at every vertex. In a $k$-uniform hypergraph, a fractional matching is perfect if and only if its size is $|V(H)|/k$. For an edge set $E$, we write $\nu^*(E)$ for the fractional matching number of the hypergraph with edge set $E$.

The following theorem of Aharoni, Holzman and Jiang will allow us to find maximum fractional matchings with few positive-weight edges.
\begin{theorem}[Aharoni, Holzman and Jiang \cite{r1}]\label{thm:AHJ}
Let $k\ge2$ be an integer, and let $t$ be a positive rational number. Let $E_1,\ldots,E_{\lceil kt\rceil}$ be sets of edges in a common $k$-uniform hypergraph, with $\nu^*(E_i)\ge t$ for every $i$. Then there exist edges $e_i\in E_i$, $i=1,\ldots,\lceil kt\rceil$, such that the hypergraph with edge set $\{e_1,\ldots,e_{\lceil kt\rceil}\}$ has a fractional matching of size $t$.
\end{theorem}

Taking all the edge sets in Theorem~\ref{thm:AHJ} to be $E(H)$ gives the following bound on the number of positive-weight edges in a maximum fractional matching.
\begin{lemma}\label{lem:support}
Let $k\ge2$ be an integer, and let $H$ be a $k$-uniform hypergraph with $\nu^*(H)=t$. Then $H$ has a fractional matching $f$ of size $t$ that is positive on at most $\lceil kt\rceil$ edges.
\end{lemma}
\begin{proof}
If $t=0$, the zero fractional matching has the required properties. Suppose that $t>0$. Since $H$ is finite, the fractional matching linear program has rational coefficients and a rational optimal value, so $t$ is rational. Apply Theorem~\ref{thm:AHJ} to $\lceil kt\rceil$ copies of $E(H)$. It gives a fractional matching of size $t$ on a set of at most $\lceil kt\rceil$ edges; extending it by zero to all other edges of $H$ proves the claim.
\end{proof}

The next lemma provides a small matching that can absorb any sufficiently small balanced set of uncovered vertices. It will be used in the final step of the proof.
\begin{lemma}[\cite{r21}]\label{lem:absorbing}
Let $n$ be sufficiently large and divisible by $3$. Let $H$ be a $(1,3)$-partite $4$-graph with partition classes $Q,P$ such that $3|Q|=|P|=n$, and every vertex in $Q$ is adjacent to every vertex in $P$ in $H$. Let $\rho,\rho',\alpha$ be constants satisfying $0<\rho'\ll\rho\ll\alpha\ll1$. If for any $u\in Q$ and distinct $v,v'\in P$ with $\dd_H(\{u,v,v'\})>0$, we have
\[
\dd_H(\{u,v\})+\dd_H(\{u,v'\})>\left(\frac12+\alpha\right)n^2,
\]
then $H$ contains a matching $M'$ such that $|M'|<\rho n$ and for any balanced subset $S\subseteq V(H)\setminus V(M')$ with $|S|<\rho'n$, $H[S\cup V(M')]$ has a perfect matching.
\end{lemma}

The next lemma bounds the size of an independent set in a $3$-graph under a degree-sum condition on adjacent vertices.
\begin{lemma}\label{lem:independent}
Let $H$ be a $3$-graph on $n$ vertices with no isolated vertices. Suppose $\dd_H(u)+\dd_H(v)>\frac58n^2$ for any distinct $u,v\in V(H)$ with $\dd_H(\{u,v\})>0$. If $J$ is an independent set in $H$, then $|J|<\frac58n$.
\end{lemma}
\begin{proof}
Suppose, for a contradiction, that $J$ is an independent
set in $H$ with $|J|\ge 5n/8$.
If there exist distinct $u,v\in J$ with
$\deg_H(\{u,v\})>0$, then, since $J$ is independent,
each of $u$ and $v$ belongs to at most
$\binom{n-1}{2}-\binom{|J|-1}{2}$ edges. Thus
\begin{align*}
\dd_H(u)+\dd_H(v)
&\le2\left(\binom{n-1}{2}-\binom{|J|-1}{2}\right)\\
&\le2\left(\binom{n-1}{2}-\binom{5n/8-1}{2}\right)
=\frac{39}{64}n^2-\frac98n<\frac58n^2,
\end{align*}
contradicting the degree-sum condition.
Thus $\dd_H(\{u,v\})=0$ for any distinct $u,v\in J$. Take an arbitrary vertex $u\in J$. Since $H$ contains no isolated vertices, there exists $v\in V(H)\setminus J$ such that $\dd_H(\{u,v\})>0$. Every edge containing $u$ has its other two vertices outside $J$, while no edge containing $v$ has two vertices in $J$. Hence
\begin{align*}
\dd_H(u)+\dd_H(v)
&\le\binom{n-|J|}{2}+\binom{n-1}{2}-\binom{|J|}{2}\\
&\le\binom{3n/8}{2}+\binom{n-1}{2}-\binom{5n/8}{2}=\frac38n^2-\frac{11}{8}n+1<\frac58n^2,
\end{align*}
again contradicting the degree-sum condition. Thus $|J|<\frac58n$ for every independent set $J$ in $H$.
\end{proof}

For partition classes $Q$ and $P$, a \emph{cross-pair} is a pair $\{u,v\}$ with $u\in Q$ and $v\in P$.
Applying Lemma~\ref{lem:independent} to the link of a vertex in $Q$, viewed as a $3$-graph on $P$, gives the following consequence.
\begin{corollary}\label{cor:independent}
Let $n\in3\Z$ and let $H$ be a balanced $(1,3)$-partite $4$-graph with partition classes $Q,P$ and $3|Q|=|P|=n$. Suppose $\dd_H(\{u,v\})>0$ for any $u\in Q$ and $v\in P$. If $\dd_H(\{u,v\})+\dd_H(\{u,v'\})>\frac58n^2$ for any $u\in Q$ and distinct $v,v'\in P$ with $\dd_H(\{u,v,v'\})>0$, then for any $u\in Q$ and any $J\subseteq P$ with $|J|\ge\frac58n$, there exists $e\in E(H)$ such that $u\in e$ and $e\setminus\{u\}\subseteq J$.
\end{corollary}

\section{The extremal case}
Throughout this section, let $\lambda=10^{-4}$. We first show that $H$ contains a perfect matching when every vertex is contained in few missing edges of some balanced template $H_4(Q,U,W)$.
\begin{lemma}\label{lem:goodvertices}
Let $n\in3\Z$ be sufficiently large. Let $H$ be a $(1,3)$-partite $4$-graph with partition classes $Q,P$, where $3|Q|=|P|=n$. Suppose that $P=U\cup W$ is a partition with $|U|=n/3$ and $|W|=2n/3$, and that
\[
|N_{H_4(Q,U,W)}(x)\setminus N_H(x)|<\lambda n^3
\]
for every $x\in V(H)$. Then $H$ contains a perfect matching.
\end{lemma}
\begin{proof}
Let $H_0=H_4(Q,U,W)$, and without loss of generality,
suppose that $E(H)\subseteq E(H_0)$.

Let $M$ be a matching of maximum size in $H$ subject to
$|e\cap U|=1$ for every $e\in M$.
Let $Q'=Q\setminus V(M)$, $U'=U\setminus V(M)$ and
$W'=W\setminus V(M)$. Then
\[
|Q'|=|U'|=\frac{|W'|}{2}=\frac n3-|M|.
\]
We first show that $|M|\ge n/4$.
Otherwise, $|U'|>n/12$ and $|W'|>n/6$.
By the choice of $M$, there is no edge of $H$ with one vertex
in each of $Q'$ and $U'$ and two vertices in $W'$.
Thus, for any $u\in Q'$, we have
\[
|N_{H_0}(u)\setminus N_H(u)|
\ge |U'|\binom{|W'|}{2}
>\frac{n^3}{12^3}>\lambda n^3,
\]
a contradiction.

Now suppose that $M$ is not a perfect matching.
Then $|Q'|=|U'|\ge1$ and $|W'|\ge2$.
Choose $u_1\in Q'$, $u_2\in U'$ and distinct $u_3,u_4\in W'$.
Let $\{e_1,e_2,e_3\}$ be any set of three distinct edges of $M$.
For each $i\in[3]$, write $e_i=\{x_i,y_i,z_i,w_i\}$,
where $x_i\in Q$, $y_i\in U$ and $z_i,w_i\in W$.
Consider the four sets
\[
\begin{aligned}
g_1&=\{u_1,y_1,z_2,w_3\},
&\qquad g_2&=\{u_2,z_1,w_2,x_3\},\\
g_3&=\{u_3,w_1,x_2,y_3\},
&\qquad g_4&=\{u_4,x_1,y_2,z_3\}.
\end{aligned}
\]
These are pairwise disjoint edges of $H_0$, each containing
exactly one vertex of $U$ and meeting each of $e_1,e_2,e_3$
and $\{u_1,u_2,u_3,u_4\}$ in exactly one vertex.
If all four belonged to $H$, replacing $e_1,e_2,e_3$ by them
would contradict the choice of $M$.
Hence at least one of them is a missing edge
$S\in E(H_0)\setminus E(H)$.

There are $\binom{|M|}{3}$ choices for $\{e_1,e_2,e_3\}$,
and different choices give distinct missing edges $S$.
Since each such $S$ contains exactly one of $u_1,u_2,u_3,u_4$,
we have
\[
\sum_{i=1}^{4}|N_{H_0}(u_i)\setminus N_H(u_i)|
\ge \binom{|M|}{3}\ge\binom{n/4}{3}.
\]
Thus, for some $i\in[4]$,
\[
|N_{H_0}(u_i)\setminus N_H(u_i)|
\ge\frac14\binom{n/4}{3}>\lambda n^3,
\]
where the last inequality holds for sufficiently large $n$,
since $\lambda=10^{-4}$. This contradicts the hypothesis.
\end{proof}

\begin{lemma}\label{lem:extreme}
Let $n\in3\Z$ be sufficiently large and $0<\eps\ll\lambda$, and let $H$ be a balanced $(1,3)$-partite $4$-graph with partition classes $Q,P$ and $3|Q|=|P|=n$. Suppose that $H$ is $\eps$-close to some $H_0=H_4(Q,U,W)$, where $P=U\cup W$ and $|U|=|W|/2=n/3$. Suppose also that $\dd_H(\{u,v\})>0$ for any $u\in Q$ and $v\in P$. If
\[
\dd_H(\{u,v\})+\dd_H(\{u,v'\})>\frac23n^2-\frac83n+2
\]
for any $u\in Q$ and distinct $v,v'\in P$ with $\dd_H(\{u,v,v'\})>0$, then $H$ has a perfect matching.
\end{lemma}
\begin{proof}
With $H_0$ as in the statement, put
\[
B=\{x\in V(H):|N_{H_0}(x)\setminus N_H(x)|\ge\sqrt\eps n^3\}.
\]
Each edge of $E(H_0)\setminus E(H)$ is counted at its four vertices, so
\[
|B|\sqrt\eps n^3
\le\sum_{x\in B}|N_{H_0}(x)\setminus N_H(x)|
\le4|E(H_0)\setminus E(H)|<4\eps n^4.
\]
Thus $|B|\le4\sqrt\eps n$. We will cover $B$ by a small matching $M$ satisfying $|V(M)\cap U|=|M|$. This identity ensures that the uncovered classes have the sizes required by Lemma~\ref{lem:goodvertices}.

We claim that $\delta(H)>n^3/20$. For any $u\in Q$ and $v\in P$, since $\dd_H(\{u,v\})>0$, there is $w\in P\setminus\{v\}$ with $\dd_H(\{u,v,w\})>0$. Thus
\[
\dd_H(\{u,v\})>\frac23n^2-\frac83n+2-\dd_H(\{u,w\})
\ge\frac23n^2-\frac83n+2-\binom n2>\frac{3n^2}{20}.
\]
For $u\in Q$ and $v\in P$, respectively, it follows that
\[
\dd_H(u)=\frac13\sum_{x\in P}\dd_H(\{u,x\})>\frac{n^3}{20},
\qquad
\dd_H(v)=\sum_{x\in Q}\dd_H(\{x,v\})>\frac{n^3}{20}.
\]
In the greedy constructions below, let $F\subseteq V(H)$ be a forbidden vertex set.
For any $x\in V(H)\setminus F$, at most $|F|\binom{n}{2}$ edges of $H$ contain $x$ and meet $F$.
Similarly, for any distinct $x,y\in V(H)\setminus F$, at most $|F|n$ edges of $H$ contain $\{x,y\}$ and meet $F$.
These bounds follow by summing over $z\in F$, since $\dd_H(\{x,z\})\le\binom{n}{2}$ and $\dd_H(\{x,y,z\})\le n$.

Let $B_Q=B\cap Q$, $B_U=B\cap U$ and $B_W=B\cap W$. First, we find a matching $M_1$ in $H$ covering $B_W$ with $|M_1|\le2|B_W|$ and $|V(M_1)\cap U|\ge|M_1|$. If $B_W=\emptyset$, take $M_1=\emptyset$. Otherwise put $b=|B_W|$.
For any $u\in Q$, let $i_H(u)$ be the largest size of a subset $I\subseteq P$ such that $\dd_H(\{u,v_1,v_2\})<n/10$ for any distinct $v_1,v_2\in I$. Let
\[
Q_1=\{u\in Q:i_H(u)\le n/4\},\qquad Q_2=Q\setminus Q_1.
\]

\noindent\textbf{Case 1: $|Q_1|\ge n/6$.}
We construct a matching $M_1'$ of size $b$, each of whose edges contains a vertex of $Q_1$ and at least two vertices of $U$. Suppose, to the contrary, that a maximum such matching has size less than $b\le4\sqrt\eps n$. Since $|Q_1|\ge n/6>b$, choose $u\in Q_1\setminus V(M_1')$. We have $|U\setminus V(M_1')|\ge n/3-3|M_1'|>n/4$. By the definition of $i_H(u)$ and the fact that $i_H(u)\le n/4$, there are distinct $v_1,v_2\in U\setminus V(M_1')$ such that $\dd_H(\{u,v_1,v_2\})\ge n/10$. Since $|V(M_1')\cap P|=3|M_1'|<3b<n/10$, we may choose $v_3\in P\setminus V(M_1')$ with $\{u,v_1,v_2,v_3\}\in E(H)$, contradicting maximality.

Since $\delta(H)>n^3/20$, we can greedily find a matching $M_1''$, disjoint from $M_1'$, covering $B_W\setminus V(M_1')$ and satisfying $|M_1''|\le|B_W\setminus V(M_1')|\le b$. Indeed, at most $8b$ vertices are forbidden at any step, excluding at most $8b\binom n2\le16\sqrt\eps n^3<n^3/20$ edges containing an uncovered target vertex. Let $M_1=M_1'\cup M_1''$. Then
\[
|M_1|\le2b,
\qquad |V(M_1)\cap U|\ge|V(M_1')\cap U|\ge2b\ge|M_1|.
\]

\noindent\textbf{Case 2: $|Q_1|<n/6$.}
For an arbitrary $u\in Q_2$, choose a set $I_H(u)\subseteq P$ of size greater than $n/4$ such that $\dd_H(\{u,v_1,v_2\})<n/10$ for all distinct $v_1,v_2\in I_H(u)$. Write $s=|I_H(u)|$. For any $v\in I_H(u)$,
\begin{align*}
\dd_H(\{u,v\})
&\le\binom{n-s}{2}+\sum_{w\in I_H(u)\setminus\{v\}}\dd_H(\{u,v,w\})\\
&<\frac12(n-s)^2+\frac{ns}{10}\le\frac{49}{160}n^2.
\end{align*}
The quadratic is convex in $s$, so its maximum on $[n/4,n]$ is attained at an endpoint. Its endpoint values are
\[
\frac12\left(\frac{3n}{4}\right)^2+\frac{n^2}{40}
=\frac{49}{160}n^2,
\qquad \frac{n^2}{10}<\frac{49}{160}n^2.
\]
Since
\[
\frac{49}{80}n^2<\frac23n^2-\frac83n+2
\]
for sufficiently large $n$, the degree-sum condition implies $\dd_H(\{u,v_1,v_2\})=0$ for all distinct $v_1,v_2\in I_H(u)$.

Define
\[
I_H'(u)=\{v\in P:\dd_H(\{u,v,w\})=0\text{ for every }w\in I_H(u)\setminus\{v\}\}.
\]
The pairwise nonadjacency just proved gives $I_H(u)\subseteq I_H'(u)$. For any $v\in I_H'(u)$,
\[
\dd_H(\{u,v\})\le\binom{n-|I_H(u)|}{2}
<\frac12\left(\frac{3n}{4}\right)^2
<\frac12\left(\frac23n^2-\frac83n+2\right).
\]
Hence the vertices of $I_H'(u)$ are pairwise nonadjacent in the link of $u$.
We claim that $|I_H'(u)|\le n/3$. Otherwise, choose $v\in I_H'(u)$. Since $\dd_H(\{u,v\})>0$, $v$ has a neighbor $w$ in the link of $u$; pairwise nonadjacency forces $w\in P\setminus I_H'(u)$. Put $s'=|I_H'(u)|\ge n/3+1$. An edge containing $\{u,v\}$ has its other two vertices outside $I_H'(u)$, whereas an edge containing $\{u,w\}$ cannot have two vertices in $I_H'(u)$. Therefore
\begin{align*}
\dd_H(\{u,v\})+\dd_H(\{u,w\})
&\le\binom{n-s'}{2}+\binom{n-1}{2}-\binom{s'}{2}\\
&=(n-1)(n-s'-1)\\
&\le(n-1)\left(\frac{2n}{3}-2\right)
=\frac23n^2-\frac83n+2,
\end{align*}
a contradiction.

For any $v\in P\setminus I_H'(u)$, the definition of $I_H'(u)$ implies that there exists $w\in I_H(u)$ such that $\dd_H(\{u,v,w\})>0$. Since the vertices of $I_H(u)$ are pairwise nonadjacent in the link of $u$,
\[
\dd_H(\{u,w\})\le\binom{n-|I_H(u)|}{2}\le\binom{3n/4}{2}.
\]
The degree-sum condition therefore yields
\[
\dd_H(\{u,v\})>\frac23n^2-\frac83n+2-\binom{3n/4}{2}.
\]
An edge containing $\{u,v\}$ and no further vertex of $U$ has both remaining vertices in $W$, so there are at most $\binom{2n/3}{2}$ such edges. Thus the number of edges containing $\{u,v\}$ and intersecting  $U$ is at least
\begin{align*}
\dd_H(\{u,v\})-\binom{2n/3}{2}
&>\frac23n^2-\frac83n+2-\binom{3n/4}{2}-\binom{2n/3}{2}\\
&=\frac{47}{288}n^2-\frac{47}{24}n+2>\frac19n^2,
\end{align*}
for sufficiently large $n$.

Now let $G$ be the bipartite graph with classes $Q_2$ and $U\cup B_W$, where $uv\in E(G)$ if and only if $u\in Q_2$,  $v\in U\cup B_W$, and $v\notin I_H'(u)$. Since $|I_H'(u)|\le n/3$ and $|U|=n/3$, every $u\in Q_2$ satisfies
\[
\dd_G(u)=|(U\cup B_W)\setminus I_H'(u)|
\ge |U|+|B_W|-|I_H'(u)|\ge b.
\]
Since $|Q_2|>b$ and $\dd_G(u)\ge b$ for every $u\in Q_2$, Hall's theorem gives a matching of size $b$, say
\[
M_0=\{u_1v_1,\ldots,u_bv_b\}.
\]
We greedily extend these pairs to a matching $M_0'=\{e_1,\ldots,e_b\}$ in $H$ such that $u_i,v_i\in e_i$ and $(e_i\setminus\{u_i,v_i\})\cap U\ne \emptyset$. At step $i$, avoid
\[
Z_i=\bigcup_{j<i}e_j\ \cup\!\bigcup_{j>i}\{u_j,v_j\}.
\]
The preceding choices ensure that $u_i,v_i\notin Z_i$. Since $|Z_i|\le4b$, at most $4bn\le16\sqrt\eps n^2<n^2/9$ candidate edges meet $Z_i$. The preceding $n^2/9$ lower bound therefore guarantees a suitable $e_i$.

Let $a_0=|V(M_0)\cap U|$, so $|V(M_0)\cap B_W|=b-a_0$. The $a_0$ pairs with $v_i\in U$ extend to edges containing at least two vertices of $U$, and the other $b-a_0$ pairs extend to edges containing at least one. Consequently,
\[
|V(M_0')\cap U|\ge2a_0+(b-a_0)=b+a_0,
\qquad |B_W\setminus V(M_0')|\le b-(b-a_0)=a_0.
\]
Using $\delta(H)>n^3/20$, choose a matching $M_0''$ disjoint from $M_0'$ that covers these remaining vertices and has size at most $a_0$. At most $4(b+a_0)\le8b$ vertices are forbidden during this construction, so the same $16\sqrt\eps n^3<n^3/20$ loss estimate used in Case~1 applies. For $M_1=M_0'\cup M_0''$, we have
\[
|M_1|\le b+a_0\le2b,
\qquad
|V(M_1)\cap U|\ge b+a_0\ge b+|M_0''|=|M_1|.
\]
This completes the construction of $M_1$ in both cases.

Next, we find a matching $M_2$ in $H-V(M_1)$ covering $(B_Q\cup B_U)\setminus V(M_1)$ such that $|M_2|\le|B_Q|+|B_U|$ and every edge of $M_2$ contains a vertex of $U$. For any $u\in Q$, the sum $\sum_{v\in U}\dd_H(\{u,v\})$ counts each edge $e$ containing $u$ exactly $|e\cap U|\le3$ times. Hence the number of edges containing $u$ and at least one vertex of $U$ is at least
\[
\frac13\sum_{v\in U}\dd_H(\{u,v\})>\frac13\cdot\frac n3\cdot\frac{3n^2}{20}=\frac{n^3}{60}.
\]
For a target vertex in $U$, we use $\delta(H)>n^3/20$. At any step, the forbidden vertices lie in $V(M_1)$ and the edges already chosen for $M_2$, so there are at most $4(2|B_W|+|B_Q|+|B_U|)\le8|B|$ of them. They exclude at most $8|B|\binom n2\le16\sqrt\eps n^3<n^3/60$ edges containing the uncovered target vertex. Thus the required greedy construction succeeds, and $|V(M_2)\cap U|\ge|M_2|$.

Put $m=|M_1|+|M_2|$ and
\[
d=|V(M_1)\cap U|-|M_1|+|V(M_2)\cap U|-|M_2|.
\]
The inequalities $|V(M_i)\cap U|\ge|M_i|$ for $i=1,2$ give $d\ge0$. Since $M_1$ and $M_2$ are disjoint and each edge contains exactly three vertices of $P$, hence at most three vertices of $U$, we also have
\[
d=|V(M_1\cup M_2)\cap U|-m\le3m-m=2m.
\]
Moreover,
\[
m\le2|B_W|+|B_Q|+|B_U|\le2|B|\le8\sqrt\eps n.
\]
For any $w\in W\setminus(V(M_1)\cup V(M_2))$, we have $w\notin B$, because $M_1$ covers $B_W$. In $H_0$, an edge containing $w$ and no vertex of $U$ is obtained by choosing one vertex of $Q$ and two vertices of $W\setminus\{w\}$. Since $w\notin B$, the number of such edges retained in $H$ is at least
\[
\frac n3\binom{2n/3-1}{2}-\sqrt\eps n^3
=\left(\frac{2}{27}-\sqrt\eps\right)n^3-\frac{n^2}{3}+\frac n3
>\frac1{15}n^3,
\]
for sufficiently small $\eps$ and sufficiently large $n$.
If $d=0$, take $M_3=\emptyset$. Otherwise, we greedily choose a matching $M_3$ of size $d$, disjoint from $M_1\cup M_2$, whose edges contain no vertex of $U$. Throughout this construction, at most $4(m+d)\le12m\le96\sqrt\eps n$ vertices are forbidden, and at least $2n/3-3(m+d)>0$ vertices of $W$ remain. Choose one such vertex $w$ at each step. Since each forbidden vertex belongs to at most
$\binom{n}{2}\le n^2/2$ edges containing $w$,
the forbidden vertices exclude at most
\[
96\sqrt{\eps}\,n\cdot\frac{n^2}{2}
=48\sqrt{\eps}\,n^3<\frac{n^3}{15}
\]
edges containing $w$, so the construction succeeds.

For $M=M_1\cup M_2\cup M_3$, the choice of $d$ gives
\[
|V(M)\cap U|=|V(M_1\cup M_2)\cap U|=m+d=|M|.
\]
Thus $M$ is a matching in $H$ satisfying the following properties:
\begin{enumerate}
\item $B\subseteq V(M)$;
\item $|V(M)\cap U|=|M|$ and $|V(M)\cap W|=3|M|-|V(M)\cap U|=2|M|$, so $|V(M)\cap Q|=|V(M)\cap U|=|V(M)\cap W|/2$;
\item $|M|=m+d\le3m\le24\sqrt\eps n$.
\end{enumerate}
Let $V'=V(H)\setminus V(M)$ and $n'=|V'\cap P|=n-3|M|\in3\Z$. Put $Q'=Q\cap V'$, $U'=U\cap V'$ and $W'=W\cap V'$, and let $H'$ and $H_0'$ be the subgraphs induced by $V'$ in $H$ and $H_0$, respectively. By property (2),
\[
|Q'|=|U'|=\frac{|W'|}{2}=\frac{n'}3,
\qquad H_0'=H_4(Q',U',W').
\]
For every $x\in V'$, property (1) gives $x\notin B$, so
\[
|N_{H_0'}(x)\setminus N_{H'}(x)|
\le |N_{H_0}(x)\setminus N_H(x)|<\sqrt\eps n^3<\lambda(n')^3,
\]
where the last inequality follows from $n'\ge(1-72\sqrt\eps)n$ and
\[
\frac{\sqrt\eps n^3}{(n')^3}
\le\frac{\sqrt\eps}{(1-72\sqrt\eps)^3}<\lambda
\]
for sufficiently small $\eps$. Lemma~\ref{lem:goodvertices} gives a perfect matching $M'$ in $H'$. Thus $M\cup M'$ is a perfect matching in $H$.
\end{proof}

\section{Fractional and almost perfect matchings}
We first prove the stabilization lemma (Lemma~\ref{lem:stabilization}),
a structural lemma (Lemma~\ref{lem:density}), and the perfect
fractional matching result (Lemma~\ref{lem:fractional}) needed in the
non-extremal case. We then construct several perfect fractional matchings
with controlled total weight on edges containing each pair
(Lemma~\ref{lem:manyfractional}). Random rounding gives an almost regular
spanning subgraph with small pair degrees (Lemma~\ref{lem:rounding}).
Finally, using the edge-cover result in Lemma~\ref{lem:cover}, we obtain
the almost perfect matching in Lemma~\ref{lem:almost}.
\begin{definition}\label{def:order}
Let $Q=\{u_1,\ldots,u_{n/3}\}$ and $P=\{v_1,\ldots,v_n\}$ be disjoint sets. We identify each pair $(\{u\},A)\in\binom Q1\times\binom P3$ with its union $\{u\}\cup A$. For
\[
e=\{u_i,v_{j_1},v_{j_2},v_{j_3}\},\qquad e'=\{u_{i'},v_{j'_1},v_{j'_2},v_{j'_3}\}\in\binom Q1\times\binom P3,
\]
where $j_1<j_2<j_3$ and $j'_1<j'_2<j'_3$, we write $e\prec e'$ if $i\le i'$ and $j_k\le j'_k$ for every $k\in[3]$.
\end{definition}
\begin{definition}\label{def:stable}
A $(1,3)$-partite $4$-graph $H_1$ with labeled partition classes $Q=\{u_1,\ldots,u_{n/3}\}$ and $P=\{v_1,\ldots,v_n\}$ is \emph{stable} if, for any $e,e'\in\binom Q1\times\binom P3$ with $e\prec e'$, we have
\[
e\in E(H_1)\ \Longrightarrow\ e'\in E(H_1).
\]
\end{definition}

The following stabilization preserves the fractional matching number and the adjacent degree-sum condition.
\begin{lemma}\label{lem:stabilization}
Let $0<\theta<2/3$. Let $H$ be a $(1,3)$-partite $4$-graph with partition classes $Q,P$ such that $3|Q|=|P|=n$. Suppose that
\[
\dd_H(\{u,v\})+\dd_H(\{u,v'\})\ge\left(\frac23-\theta\right)n^2
\]
for any $u\in Q$ and distinct $v,v'\in P$ with $\dd_H(\{u,v,v'\})>0$. Then there is a $(1,3)$-partite $4$-graph $H''$ on the same partition classes satisfying:
\begin{enumerate}[label=(\roman*)]
\item $E(H)\subseteq E(H'')$;
\item $H''$ is stable with respect to some labeling $Q=\{u_1,\ldots,u_{n/3}\}$ and $P=\{v_1,\ldots,v_n\}$;
\item $\nu^*(H'')=\nu^*(H)$;
\item for any $u_i\in Q$ and distinct $v_j,v_k\in P$ with $\dd_{H''}(\{u_i,v_j,v_k\})>0$,
\[
\dd_{H''}(\{u_i,v_j\})+\dd_{H''}(\{u_i,v_k\})\ge\left(\frac23-\theta\right)n^2.
\]
\end{enumerate}
\end{lemma}
\begin{proof}
A fractional vertex cover is a function $w:V(H)\to[0,1]$ such that $\sum_{x\in e}w(x)\ge1$ for every $e\in E(H)$. By linear programming duality, there is such a cover with $\sum_{x\in V(H)}w(x)=\nu^*(H)$. Label $Q$ and $P$ in nondecreasing order of $w$, and let $H'$ have vertex set $V(H)$ and edge set
\[
E(H')=\left\{e\in\binom Q1\times\binom P3:\sum_{x\in e}w(x)\ge1\right\}.
\]
Then $H\subseteq H'$, and $w$ is also a fractional vertex cover of $H'$. For any $e\in E(H')$ and $e'\in\binom Q1\times\binom P3$ with $e\prec e'$, the ordering of the vertex weights gives
\[
\sum_{x\in e'}w(x)\ge\sum_{x\in e}w(x)\ge1.
\]
Thus $e'\in E(H')$ by the definition of $H'$, proving that $H'$ is stable. Consequently,
\[
\nu^*(H)\le\nu^*(H')\le\sum_{x\in V(H)}w(x)=\nu^*(H).
\]

We construct $H''$ by an iterative process. Let $H_0=H'$. For each $t\ge0$, proceed as follows.
\begin{enumerate}
\item Check whether
\[
\dd_{H_t}(\{u_i,v_j\})+\dd_{H_t}(\{u_i,v_k\})
\ge\left(\frac23-\theta\right)n^2
\]
holds for every $u_i\in Q$ and $v_j,v_k\in P$ with $j<k$ and $\dd_{H_t}(\{u_i,v_j,v_k\})>0$. If it does, set $H''=H_t$ and stop.
\item Otherwise, choose $u_{i_t}\in Q$ and $v_{j_t},v_{k_t}\in P$ with $j_t<k_t$ such that
\[
\dd_{H_t}(\{u_{i_t},v_{j_t},v_{k_t}\})>0,
\qquad
\dd_{H_t}(\{u_{i_t},v_{j_t}\})+\dd_{H_t}(\{u_{i_t},v_{k_t}\})
<\left(\frac23-\theta\right)n^2,
\]
and $i_t+j_t+k_t$ is minimum among all triples satisfying these two conditions. Define $H_{t+1}$ by
\[
V(H_{t+1})=V(H),\qquad
E(H_{t+1})=E(H_t)\setminus
\{e\in E(H_t):\{u_{i_t},v_{j_t},v_{k_t}\}\subseteq e\}.
\]
\end{enumerate}
The process terminates after finitely many steps, since the condition $\dd_{H_t}(\{u_{i_t},v_{j_t},v_{k_t}\})>0$ ensures that at least one edge is deleted in each application of Step~(2).

We prove by induction that $H_t$ is stable and $E(H)\subseteq E(H_t)$ for every $t$. This is true for $t=0$ by the construction of $H'$. Assume that $H_t$ is stable and $E(H)\subseteq E(H_t)$, and suppose that Step~(2) produces $H_{t+1}$. We show that the same two properties hold for $H_{t+1}$.

\smallskip
\noindent\emph{First, $E(H)\subseteq E(H_{t+1})$.}
By the induction hypothesis and the choice of $\{u_{i_t},v_{j_t},v_{k_t}\}$,
\begin{align*}
\dd_H(\{u_{i_t},v_{j_t}\})+\dd_H(\{u_{i_t},v_{k_t}\})
&\le \dd_{H_t}(\{u_{i_t},v_{j_t}\})+\dd_{H_t}(\{u_{i_t},v_{k_t}\})\\
&<\left(\frac23-\theta\right)n^2.
\end{align*}
Hence the degree-sum hypothesis on $H$ implies
\[
\dd_H(\{u_{i_t},v_{j_t},v_{k_t}\})=0.
\]
Thus no edge of $H$ contains $\{u_{i_t},v_{j_t},v_{k_t}\}$, so none of the edges deleted in Step~(2) belongs to $H$. Therefore $E(H)\subseteq E(H_{t+1})$.

\smallskip
\noindent\emph{Second, $H_{t+1}$ is stable.}
Suppose not. Then there exist $e\in E(H_{t+1})$ and $e'\notin E(H_{t+1})$ such that $e\prec e'$. Since $e\in E(H_t)$ and $H_t$ is stable, we have $e'\in E(H_t)$. Hence $e'$ was deleted in Step~(2), whereas $e$ was not. Therefore
\[
\{u_{i_t},v_{j_t},v_{k_t}\}\subseteq e',
\qquad
\{u_{i_t},v_{j_t},v_{k_t}\}\nsubseteq e.
\]
Because $e\prec e'$, by taking in $e$ the $Q$-vertex and the two $P$-vertices in the corresponding positions of $u_{i_t},v_{j_t},v_{k_t}$ in $e'$, we obtain a triple
\[
\{u_{i'_t},v_{j'_t},v_{k'_t}\}\subseteq e
\]
with
\[
i'_t\le i_t,\qquad j'_t\le j_t,\qquad k'_t\le k_t,
\]
and at least one of these inequalities is strict. Thus
\[
i'_t+j'_t+k'_t<i_t+j_t+k_t.
\]
Since $e\in E(H_t)$,
\[
\dd_{H_t}(\{u_{i'_t},v_{j'_t},v_{k'_t}\})>0.
\]
Moreover, the stability of $H_t$ implies that pair degrees are nondecreasing in each index. Hence
\[
\dd_{H_t}(\{u_{i'_t},v_{j'_t}\})\le \dd_{H_t}(\{u_{i_t},v_{j_t}\}),
\qquad
\dd_{H_t}(\{u_{i'_t},v_{k'_t}\})\le \dd_{H_t}(\{u_{i_t},v_{k_t}\}).
\]
Consequently,
\[
\dd_{H_t}(\{u_{i'_t},v_{j'_t}\})+
\dd_{H_t}(\{u_{i'_t},v_{k'_t}\})
<\left(\frac23-\theta\right)n^2.
\]
Thus $\{u_{i'_t},v_{j'_t},v_{k'_t}\}$ also satisfies the two conditions in Step~(2), but has a smaller sum of indices, contradicting the choice of $\{u_{i_t},v_{j_t},v_{k_t}\}$. Therefore $H_{t+1}$ is stable.

At termination, $H''$ satisfies (i) and (ii) by the induction, and (iv) by Step~(1). Finally, $H\subseteq H''\subseteq H'$ gives
\[
\nu^*(H)\le\nu^*(H'')\le\nu^*(H')=\nu^*(H),
\]
which proves (iii).
\end{proof}

The next lemma captures a key structural feature of the non-extremal case.
\begin{lemma}\label{lem:density}
Let $n\in3\Z$ be sufficiently large and $0<\theta\ll\eps\ll1$. Let $H$ be a $(1,3)$-partite $4$-graph with partition classes $Q,P$ such that $3|Q|=|P|=n$ and
\[
\dd_H(\{u,v\})+\dd_H(\{u,v'\})\ge\left(\frac23-\theta\right)n^2
\]
for any $u\in Q$ and distinct $v,v'\in P$ with $\dd_H(\{u,v,v'\})>0$. Suppose that $\dd_H(\{u,v\})>0$ for every $u\in Q$ and $v\in P$. If $H$ is not $\eps$-close to any $H_4(Q,U,W)$ with $P=U\cup W$ and $|U|=|W|/2=n/3$, then for any $Q_1\subseteq Q$ and $U_1\subseteq P$ with
\[
|Q_1|,|U_1|\ge\left(\frac13-2\sqrt\theta\right)n,
\]
there are at least $\theta n^4$ edges $e\in E(H)$ satisfying $|e\cap Q_1|=1$ and $|e\cap U_1|\ge2$.
\end{lemma}
\begin{proof}
Suppose, to the contrary, that for some $Q_1\subseteq Q$ and $U_1\subseteq P$ satisfying the size conditions, fewer than $\theta n^4$ edges $e\in E(H)$ satisfy $|e\cap Q_1|=1$ and $|e\cap U_1|\ge2$. If $|U_1|>n/3$, replace $U_1$ by a subset of size $n/3$. This preserves the lower bound on $|U_1|$ and cannot increase the number of these edges. Thus we may assume $|U_1|\le n/3$. Put $\eta=\theta^{1/4}$, where we may assume $\eta\le1/100$ and $4\eta<\eps$.

Choose a fixed set $U_2\subseteq P$ containing $U_1$ with $|U_2|=n/3$, put $W_2=P\setminus U_2$, and let $H_1=H_4(Q,U_2,W_2)$. We shall prove that $|E(H_1)\setminus E(H)|<\eps n^4$. More precisely, for all but a small number of vertices $u\in Q$, we will show that few edges of $H_1$ containing $u$ are missing from $H$, and then sum over $Q$.
Since $|U_1|\ge(1/3-2\eta^2)n$, we have
\begin{equation}\label{eq:l19:extension}
|U_2\setminus U_1|=\frac n3-|U_1|\le2\eta^2n.
\end{equation}
For any $u\in Q$, an edge of $H_1$ containing $u$ has either one vertex in $U_2$ and two in $W_2$, or three vertices in $W_2$. Hence
\begin{equation}\label{eq:l19:template-degree}
\dd_{H_1}(u)=\frac n3\binom{2n/3}{2}+\binom{2n/3}{3}
\le\frac n3\cdot\frac{(2n/3)^2}{2}+\frac{(2n/3)^3}{6}
=\frac{10}{81}n^3.
\end{equation}

Let
\[
\mathcal D=\{e\in E(H):|e\cap Q_1|=1\text{ and }|e\cap U_1|\ge2\}.
\]
Define $H'$ to be the hypergraph obtained by deleting exactly the edges in $\mathcal D$. Thus $V(H')=V(H)$ and $E(H')=E(H)\setminus\ \mathcal D$.
 By the contrary assumption, $|\mathcal D|<\theta n^4$. Let
\[
A=\{u\in Q_1:\dd_H(u)-\dd_{H'}(u)>\sqrt\theta n^3\},\qquad Q_2=Q_1\setminus A.
\]
Each deleted edge contains exactly one vertex of $Q_1$, so
\[
|A|\sqrt\theta n^3\le\sum_{u\in Q_1}\bigl(\dd_H(u)-\dd_{H'}(u)\bigr)
=|\mathcal D|<\theta n^4.
\]
Thus $|A|<\sqrt\theta n$. Combining this with $|Q\setminus Q_1|=n/3-|Q_1|\le2\sqrt\theta n$ gives
\begin{equation}\label{eq:l19:exceptional}
|Q\setminus Q_2|=|Q\setminus Q_1|+|A|<3\sqrt\theta n=3\eta^2n.
\end{equation}
By the definition of $A$, every $u\in Q_2$ satisfies
\begin{equation}\label{eq:l19:vertex-loss}
\dd_H(u)-\dd_{H'}(u)\le\sqrt\theta n^3=\eta^2n^3.
\end{equation}
Fix an arbitrary $u\in Q_2$, and let
\[
B_u=\{v\in U_1:\dd_H(\{u,v\})-\dd_{H'}(\{u,v\})\le\eta n^2\}.
\]
Each deleted edge $\{u,x,y,z\}$ contributes one to each of the three degree losses at $\{u,x\}$, $\{u,y\}$ and $\{u,z\}$. Therefore, by \eqref{eq:l19:vertex-loss},
\[
|U_1\setminus B_u|\eta n^2
\le\sum_{v\in P}\bigl(\dd_H(\{u,v\})-\dd_{H'}(\{u,v\})\bigr)
=3\bigl(\dd_H(u)-\dd_{H'}(u)\bigr)\le3\eta^2n^3.
\]
Dividing by $\eta n^2$ gives $|U_1\setminus B_u|\le3\eta n$. Since $|U_1|\ge(1/3-2\eta^2)n$ and $2\eta^2\le\eta$, it follows that
\begin{equation}\label{eq:l19:B-size}
|B_u|\ge|U_1|-3\eta n\ge\left(\frac13-2\eta^2-3\eta\right)n
\ge\left(\frac13-4\eta\right)n>0.
\end{equation}

Since $u\in Q_2\subseteq Q_1$, no edge of $H'$ contains $u$ and at least two vertices of $U_1$. Thus an edge of $H'$ containing $\{u,v\}$ with $v\in B_u\subseteq U_1$ has its other two vertices in $P\setminus U_1$. By the definition of $B_u$,
\begin{equation}\label{eq:l19:B-upper}
\begin{aligned}
\dd_H(\{u,v\})
&\le\dd_{H'}(\{u,v\})+\eta n^2
\le\binom{n-|U_1|}{2}+\eta n^2\\
&\le\left[\frac12\left(\frac23+2\eta^2\right)^2+\eta\right]n^2
\le\left(\frac29+2\eta\right)n^2
<\frac12\left(\frac23-\theta\right)n^2.
\end{aligned}
\end{equation}
The last line uses $n-|U_1|\le(2/3+2\eta^2)n$, $\theta=\eta^4$ and $\eta\le1/100$.
If distinct $v,v'\in B_u$ satisfied $\dd_H(\{u,v,v'\})>0$, summing \eqref{eq:l19:B-upper} for $v$ and $v'$ would contradict the degree-sum condition. Hence no edge of $H$ contains $u$ and two vertices of $B_u$.
Consequently, for $w\in P\setminus B_u$, the other two vertices of an edge containing $\{u,w\}$ cannot both lie in $B_u$. Using \eqref{eq:l19:B-size}, we obtain
\begin{equation}\label{eq:l19:outside-upper}
\dd_H(\{u,w\})\le\binom{n-1}{2}-\binom{|B_u|}{2}
\le\frac{n^2-|B_u|^2}{2}
\le\frac12\left[1-\left(\frac13-4\eta\right)^2\right]n^2
\le\left(\frac49+2\eta\right)n^2.
\end{equation}
For each $v\in B_u$, since $\dd_H(\{u,v\})>0$ and no edge of $H$ contains $u$ and two vertices of $B_u$, there exists $w\in P\setminus B_u$ such that $\dd_H(\{u,v,w\})>0$. Applying the degree-sum condition and \eqref{eq:l19:outside-upper}, and using $\theta=\eta^4\le\eta$, gives
\begin{equation}\label{eq:l19:B-lower}
\dd_H(\{u,v\})\ge\left(\frac23-\theta\right)n^2-\dd_H(\{u,w\})
\ge\left(\frac29-2\eta-\theta\right)n^2
\ge\left(\frac29-3\eta\right)n^2.
\end{equation}

We also need a lower bound for the degrees $\dd_H(\{u,w\})$ of many vertices $w$ outside $B_u$. Choose $v_0\in B_u$, which is possible by \eqref{eq:l19:B-size}, and put
\[
R_u=\{w\in P\setminus\{v_0\}:\dd_H(\{u,v_0,w\})>0\}.
\]
Since no edge contains $u$ and two vertices of $B_u$, we have $R_u\cap B_u=\emptyset$. Every edge containing $\{u,v_0\}$ has its other two vertices in $R_u$. Thus \eqref{eq:l19:B-lower} gives
\[
\frac{|R_u|^2}{2}\ge\binom{|R_u|}{2}\ge\dd_H(\{u,v_0\})
\ge\left(\frac29-3\eta\right)n^2
>\frac12\left(\frac23-5\eta\right)^2n^2.
\]
The last inequality follows from
$(2/9-3\eta)-\tfrac12(2/3-5\eta)^2=\eta/3-25\eta^2/2>0$ for $0<\eta\le1/100$.
Since $2/3-5\eta>0$, we conclude that
\begin{equation}\label{eq:l19:R-size}
|R_u|>\left(\frac23-5\eta\right)n.
\end{equation}
For each $w\in R_u$, the defining condition $\dd_H(\{u,v_0,w\})>0$ allows us to apply the degree-sum hypothesis. Together with the upper bound \eqref{eq:l19:B-upper} for $\dd_H(\{u,v_0\})$, this gives
\begin{equation}\label{eq:l19:R-lower}
\dd_H(\{u,w\})\ge\left(\frac23-\theta\right)n^2-\dd_H(\{u,v_0\})
\ge\left(\frac49-2\eta-\theta\right)n^2
\ge\left(\frac49-3\eta\right)n^2.
\end{equation}
Since $B_u$ and $R_u$ are disjoint and each edge containing $u$ is counted at its three vertices in $P$, the size bounds \eqref{eq:l19:B-size}, \eqref{eq:l19:R-size} and the degree bounds \eqref{eq:l19:B-lower}, \eqref{eq:l19:R-lower} yield
\begin{equation}\label{eq:l19:total-degree}
\begin{aligned}
\dd_H(u)&=\frac13\sum_{x\in P}\dd_H(\{u,x\})\\
&\ge\frac13\left[|B_u|\left(\frac29-3\eta\right)+|R_u|\left(\frac49-3\eta\right)\right]n^2\\
&\ge\frac13\left[\left(\frac13-4\eta\right)\left(\frac29-3\eta\right)+\left(\frac23-5\eta\right)\left(\frac49-3\eta\right)\right]n^3\\
&=\left(\frac{10}{81}-\frac{55}{27}\eta+9\eta^2\right)n^3
>\left(\frac{10}{81}-\frac52\eta\right)n^3.
\end{aligned}
\end{equation}

We now compare the edges containing $u$ with those of the fixed hypergraph $H_1$.
An edge of $H'$ containing $u$ but not belonging to $H_1$ must contain at least two vertices of $U_2$. Since it contains at most one vertex of $U_1$, it must contain a vertex of $U_2\setminus U_1$. For each $z\in U_2\setminus U_1$, at most $\binom{n-1}{2}$ edges contain $\{u,z\}$. Hence, by \eqref{eq:l19:extension}, at most $2\eta^2n\cdot n^2/2=\eta^2n^3$ edges of $H'$ containing $u$ lie outside $H_1$. Combining this with \eqref{eq:l19:vertex-loss} and \eqref{eq:l19:total-degree}, we obtain
\begin{equation}\label{eq:l19:common-edges}
\begin{aligned}
|\{e\in E(H')\cap E(H_1):u\in e\}|
&\ge\dd_{H'}(u)-|U_2\setminus U_1|\binom{n-1}{2}\\
&\ge\dd_H(u)-\eta^2n^3-\eta^2n^3\\
&>\left(\frac{10}{81}-\frac52\eta-2\eta^2\right)n^3
\ge\left(\frac{10}{81}-3\eta\right)n^3,
\end{aligned}
\end{equation}
where the last inequality uses $2\eta^2\le\eta/2$.
Since $H'\subseteq H$, \eqref{eq:l19:template-degree} and \eqref{eq:l19:common-edges} imply
\[
\begin{aligned}
|\{e\in E(H_1)\setminus E(H):u\in e\}|
&\le\dd_{H_1}(u)-|\{e\in E(H')\cap E(H_1):u\in e\}|\\
&<3\eta n^3.
\end{aligned}
\]
As $u\in Q_2$ was arbitrary, this bound holds for every $u\in Q_2$.
For each $u\in Q\setminus Q_2$, we use the bound $\binom n3$, since an edge containing $u$ is determined by its other three vertices in $P$.
Every missing edge contains exactly one vertex of $Q$. Summing over $Q$ and using \eqref{eq:l19:exceptional}, $|Q_2|\le n/3$ and $\binom n3\le n^3/6$, we obtain
\begin{align*}
|E(H_1)\setminus E(H)|
&<|Q_2|\cdot3\eta n^3+|Q\setminus Q_2|\binom n3\\
&\le\frac n3\cdot3\eta n^3+3\eta^2n\cdot\frac{n^3}{6}
=\left(\eta+\frac{\eta^2}{2}\right)n^4
<2\eta n^4<\eps n^4.
\end{align*}
Thus $H$ is $\eps$-close to the fixed $H_1$, contradicting the hypothesis.
\end{proof}

The next lemma shows that, under the stated degree conditions, the edge-existence condition implied by Lemma~\ref{lem:density} guarantees a perfect fractional matching.
\begin{lemma}\label{lem:fractional}
Let $n\in3\Z$ be sufficiently large and $0<\theta\ll1$. Let $H$ be a $(1,3)$-partite $4$-graph with partition classes $Q,P$ such that $3|Q|=|P|=n$ and
\[
\dd_H(\{u,v\})+\dd_H(\{u,v'\})\ge\left(\frac23-\theta\right)n^2
\]
for any $u\in Q$ and distinct $v,v'\in P$ with $\dd_H(\{u,v,v'\})>0$. Suppose that $\dd_H(\{u,v\})>0$ for every $u\in Q$ and $v\in P$. If, for any $Q_1\subseteq Q$ and $U_1\subseteq P$ with $|Q_1|,|U_1|\ge(1/3-2\sqrt\theta)n$, there is an edge $e\in E(H)$ such that $|e\cap Q_1|=1$ and $|e\cap U_1|\ge2$, then $H$ contains a perfect fractional matching.
\end{lemma}
\begin{proof}
Let $H''$ be a hypergraph given by Lemma~\ref{lem:stabilization}, with a stable labeling $Q=\{u_1,\ldots,u_{n/3}\}$ and $P=\{v_1,\ldots,v_n\}$. Since $\nu^*(H'')=\nu^*(H)$, it suffices to show that $H''$ has a perfect fractional matching.

Let $G=N_{H''}(u_1)$, viewed as a $3$-graph on $P$. Stability gives
\[
N_{H''}(u_1)\subseteq N_{H''}(u_2)\subseteq\cdots\subseteq N_{H''}(u_{n/3}).
\]
Thus, if $G$ has a perfect matching $\{e_1,\ldots,e_{n/3}\}$, each $e_i$ also belongs to $N_{H''}(u_i)$, giving a perfect matching $\{\{u_i\}\cup e_i:i\in[n/3]\}$ in $H''$. Thus we may assume that $G$ has no perfect matching. It has no isolated vertices because $H\subseteq H''$ and $\dd_H(\{u_1,v\})>0$ for every $v\in P$. By Lemma~\ref{lem:stabilization} (iv), every adjacent pair $v_j,v_k$ satisfies
\[
\dd_G(v_j)+\dd_G(v_k)\ge\left(\frac23-\theta\right)n^2.
\]
Taking $\gamma=1/30$ and using $2/3-\theta>3/5+\gamma$, Theorem~\ref{thm:stability} shows that $G$ is a subgraph of a copy of $H^2_{n,n/3}$. In particular, there is a set $U_0\subseteq P$ of size $n/3+1$ whose vertices are pairwise nonadjacent in $G$.

Let
\[
U=\{v\in P:\dd_G(\{v,v'\})=0\text{ for every }v'\in U_0\setminus\{v\}\},\qquad W=P\setminus U.
\]
Then $U_0\subseteq U$. For every $v\in U$,
\[
\dd_G(v)\le\binom{n-|U_0|}{2}<\frac12\left(\frac23-\theta\right)n^2.
\]
Thus the degree-sum condition implies that the vertices of $U$ are pairwise nonadjacent in $G$. Put $s=|U|$. A vertex of $U$ has a neighbor outside $U$, so
\[
\left(\frac23-\theta\right)n^2
\le\binom{n-s}{2}+\binom{n-1}{2}-\binom{s}{2}
=n^2-ns-2n+s+1\le n(n-s).
\]
Hence
\[
\frac n3+1\le s\le\left(\frac13+\theta\right)n.
\]

Let $G'=H_3(U,W)$. We have $G\subseteq G'$. Vertices in $U$ have degree $\binom{n-s}{2}$ in $G'$, and vertices in $W$ have degree $\binom{n-1}{2}-\binom{s}{2}$. Since $G\subseteq G'$, we have
\[
|N_{G'}(v)\setminus N_G(v)|=\dd_{G'}(v)-\dd_G(v)
\qquad(v\in P).
\]
We estimate this difference separately for vertices in $U$ and $W$.

For $v\in U$, the absence of isolated vertices in $G$ and the pairwise nonadjacency of the vertices of $U$ imply that there exists $w\in W$ with $\dd_G(\{v,w\})>0$. The degree-sum condition gives
$\dd_G(v)\ge(2/3-\theta)n^2-\dd_G(w)$.
Also, $\dd_G(w)\le\dd_{G'}(w)=\binom{n-1}{2}-\binom{s}{2}$. Therefore,
\begin{align*}
|N_{G'}(v)\setminus N_G(v)|
&=\binom{n-s}{2}-\dd_G(v)\\
&\le\binom{n-s}{2}+\dd_G(w)-\left(\frac23-\theta\right)n^2\\
&\le\binom{n-s}{2}+\binom{n-1}{2}-\binom{s}{2}
-\left(\frac23-\theta\right)n^2.
\end{align*}

For $v\in W$, the definition of $U$ implies that there exists $w\in U_0\subseteq U$ with $\dd_G(\{v,w\})>0$. Applying the degree-sum condition to $v,w$ and using $\dd_G(w)\le\dd_{G'}(w)=\binom{n-s}{2}$, we obtain
\begin{align*}
|N_{G'}(v)\setminus N_G(v)|
&=\binom{n-1}{2}-\binom{s}{2}-\dd_G(v)\\
&\le\binom{n-1}{2}-\binom{s}{2}+\dd_G(w)
-\left(\frac23-\theta\right)n^2\\
&\le\binom{n-s}{2}+\binom{n-1}{2}-\binom{s}{2}
-\left(\frac23-\theta\right)n^2.
\end{align*}
Thus the same bound holds for every $v\in P$. Expanding the three binomial coefficients gives
\[
\binom{n-s}{2}+\binom{n-1}{2}-\binom{s}{2}
=(n-1)(n-s-1).
\]
Since $s\ge n/3+1$, we have $n-s-1\le2n/3-2$. Consequently, for every $v\in P$,
\begin{align*}
|N_{G'}(v)\setminus N_G(v)|
&\le(n-1)(n-s-1)-\left(\frac23-\theta\right)n^2\\
&\le(n-1)\left(\frac{2n}{3}-2\right)-\left(\frac23-\theta\right)n^2\\
&=\theta n^2-\frac83n+2<2\theta n^2,
\end{align*}
where the final strict inequality follows from $\theta>0$ and $n\ge1$.

For each $i \in [n/3]$, write $G_i=N_{H''}(u_i)$ as a $3$-graph on $P$, so $G_1=G$. Stability gives $G\subseteq G_i$ for every $i$, and therefore
\[
|N_{G'}(v)\setminus N_{G_i}(v)|
\le |N_{G'}(v)\setminus N_G(v)|<2\theta n^2
\qquad(i \in [n/3],\  v\in P).
\]
Let $H_2=H_4(Q,U,W)$, with $|U|=s$ and $|W|=n-s$. Since $s>n/3$, this is not a balanced template. For $u_i\in Q$, each missing triple in the link is counted at its three vertices, so
\[
|N_{H_2}(u_i)\setminus N_{H''}(u_i)|
=\frac13\sum_{v\in P}|N_{G'}(v)\setminus N_{G_i}(v)|
<\frac23\theta n^3.
\]
For $v\in P$, similarly,
\[
|N_{H_2}(v)\setminus N_{H''}(v)|
=\sum_{i=1}^{n/3}|N_{G'}(v)\setminus N_{G_i}(v)|
<\frac23\theta n^3.
\]

We now construct a perfect matching in $H''$. Put $d=s-n/3\le\theta n$. We first greedily choose a matching $M_1$ of size $d$ in $H$, with every edge containing at least two vertices of $U$. Suppose that $j<d$ edges have been chosen. The remaining sets in $Q$ and $U$ have sizes at least $n/3-d$ and $s-3d\ge n/3-2d$, respectively. Both sets have size at least $(1/3-2\sqrt\theta)n$. By the last hypothesis of Lemma~20, there is an
edge of $H$ containing an uncovered vertex
$u\in Q$ and two distinct uncovered vertices
$v,w\in U$. Since $H\subseteq H''$, this edge also belongs to $H''$.

The fourth vertex of this edge need not be uncovered. To obtain a disjoint edge, use the degree-sum condition to choose one of $v,w$, say $v$, with $\dd_H(\{u,v\})\ge(1/3-\theta/2)n^2$. Since $|W|=n-s\le2n/3$, the number of edges that contain $\{u,v\}$ and another vertex of $U$ and avoid all previously covered vertices is at least
\[
\dd_H(\{u,v\})-\binom{|W|}{2}-4jn
\ge\left(\frac19-\frac\theta2\right)n^2-4\theta n^2
=\left(\frac19-\frac{9\theta}{2}\right)n^2>0.
\]
Here at most $4jn$ candidate edges meet the $4j$ previously covered vertices. Thus a suitable next edge exists, and the construction continues until $|M_1|=d$.

Each of the $d$ edges of $M_1$ contains either two or three vertices of $U$, so
\[
2d\le|V(M_1)\cap U|\le3d.
\]
Put $b=|V(M_1)\cap U|-2d$. It follows that $0\le b\le d$. By Corollary~\ref{cor:independent}, we can greedily choose a matching $M_2$ of size $b$ in $H-V(M_1)$, with every edge containing no vertex of $U$. To see this, choose an uncovered vertex of $Q$ at each step and apply Corollary~\ref{cor:independent}  in $H$, with $J$ equal to the uncovered vertices of $W$. At least $n/3-d-b>0$ vertices of $Q$ remain. Initially $|W|=2n/3-d$; $M_1$ covers at most $d$ vertices of $W$, and fewer than $b\le d$ edges have been chosen for $M_2$. Thus the number of uncovered vertices of $W$ is at least
\[
\left(\frac{2n}{3}-d\right)-d-3b
\ge\frac{2n}{3}-5d
\ge\left(\frac23-5\theta\right)n>\frac{5n}{8}.
\]
Thus, for sufficiently small $\theta$, Corollary~\ref{cor:independent} applies at each step and yields an edge entirely among the uncovered vertices.

Let
\[
Q'=Q\setminus(V(M_1)\cup V(M_2)),\quad
U'=U\setminus(V(M_1)\cup V(M_2)),\quad
W'=W\setminus(V(M_1)\cup V(M_2)).
\]
We have $|V(M_1)\cap U|=2d+b$ and $|V(M_1)\cap W|=3d-(2d+b)=d-b$. Since every edge of $M_2$ contains three vertices of $W$ and none of $U$,
\begin{align*}
|Q'|&=\frac n3-d-b,\\
|U'|&=\left(\frac n3+d\right)-(2d+b)=\frac n3-d-b,\\
|W'|&=\left(\frac{2n}{3}-d\right)-(d-b)-3b
=2\left(\frac n3-d-b\right).
\end{align*}
Thus $|Q'|=|U'|=|W'|/2$.
Let $n'=|U'|+|W'|=n-3(d+b)\ge(1-6\theta)n$, let $H^*=H''[Q'\cup U'\cup W']$, and let $H_2'=H_4(Q',U',W')$. Now $H_2'$ is a balanced template, with $|Q'|=|U'|=n'/3$ and $|W'|=2n'/3$. For every $v\in V(H^*)$,
\[
|N_{H_2'}(v)\setminus N_{H^*}(v)|
\le|N_{H_2}(v)\setminus N_{H''}(v)|
<\frac23\theta n^3<\lambda(n')^3.
\]
Here $n'\in3\Z$ is sufficiently large, and the last inequality follows from
\[
\frac{(2/3)\theta n^3}{(n')^3}
\le\frac{2\theta}{3(1-6\theta)^3}<\lambda
\]
for sufficiently small $\theta$. Lemma~\ref{lem:goodvertices} gives a perfect matching $M_3$ in $H^*$. Thus $M_1\cup M_2\cup M_3$ is a perfect matching in $H''$. It follows that $\nu^*(H)=\nu^*(H'')=n/3$, so $H$ has a perfect fractional matching.
\end{proof}

\Needspace{20\baselineskip}
We will apply the preceding lemmas repeatedly while controlling the total fractional weight on edges containing each pair of vertices.
\begin{lemma}\label{lem:manyfractional}
Let $n\in3\Z$ be sufficiently large and $0<\theta\ll\eps\ll1$. Let $H$ be a $(1,3)$-partite $4$-graph with partition classes $Q,P$ such that $3|Q|=|P|=n$ and
\[
\dd_H(\{u,v\})+\dd_H(\{u,v'\})\ge\left(\frac23-\frac\theta2\right)n^2
\]
for any $u\in Q$ and distinct $v,v'\in P$ with $\dd_H(\{u,v,v'\})>0$. Suppose that $\dd_H(\{u,v\})>0$ for every $u\in Q$ and $v\in P$. If $H$ is not $\eps$-close to any $H_4(Q,U,W)$ with $P=U\cup W$ and $|U|=|W|/2=n/3$, then, with $t=\lfloor n^{0.2}\rfloor$, there are perfect fractional matchings $f_1,\ldots,f_t$ in $H$ satisfying:
\begin{enumerate}
\item $|E_i|\le4n$, where $E_i=\{e\in E(H):f_i(e)>0\}$;
\item $E_i\cap E_j=\emptyset$ whenever $1\le i<j\le t$;
\item $\displaystyle\sum_{i=1}^t\sum_{\substack{e\in E(H)\\\{x,y\}\subseteq e}} f_i(e)\le3$ for all distinct $x,y\in V(H)$.
\end{enumerate}
\end{lemma}
\begin{proof}
Suppose that $f_1,\ldots,f_r$ have been constructed with the required properties, where $0\le r<t$. Define
\[
X=\left\{\{x,y\}\in\binom{V(H)}2:
\sum_{i=1}^r\sum_{\substack{e\in E(H)\\\{x,y\}\subseteq e}}f_i(e)\ge2\right\},
\qquad
X_x=\{y\in V(H)\setminus\{x\}:\{x,y\}\in X\}.
\]
Let $E_0$ consist of all edges of $H$ containing a pair in $X$, and obtain $H_r$ from $H$ by deleting $E_0\cup E_1\cup\cdots\cup E_r$.

For every $x\in V(H)$, an edge containing $x$ has three other vertices, and each $f_i$ assigns total weight $1$ to the edges containing $x$. Hence
\[
2|X_x|\le\sum_{y\in X_x}\sum_{i=1}^r\sum_{\substack{e\in E(H)\\\{x,y\}\subseteq e}}f_i(e)
\le\sum_{i=1}^r\sum_{\substack{e\in E(H)\\x\in e}}3f_i(e)=3r.
\]
Since $|V(H)|=4n/3$, it follows that
\[
|X_x|\le\frac32r\le\frac32n^{0.2},\qquad
|X|=\frac12\sum_{x\in V(H)}|X_x|
\le\frac12\cdot\frac{4n}{3}\cdot\frac{3r}{2}=nr\le n^{1.2}.
\]
Since $H$ is $(1,3)$-partite with $|Q|=n/3$ and $|P|=n$, every pair of distinct vertices has degree at most $\binom n2$. Therefore
\[
|E_0|\le |X|\binom n2\le\frac12n^{3.2},\qquad
\sum_{i=1}^r|E_i|\le4rn\le4n^{1.2}.
\]
A pair $p\in\binom{V(H)}2$ is \emph{incident with} a vertex $x$ if $x\in p$.
To count the edges of $E_0$ containing a fixed vertex $x$, consider the pairs in $X$ contained in these edges.
There are $|X_x|$ pairs in $X$ incident with $x$, and each is contained in at most $\binom n2$ edges.
For each pair $\{y,z\}\in X$ with $x\notin\{y,z\}$, at most $n$ edges contain $\{x,y,z\}$, since any triple has degree at most $n$.
Thus at most $|X_x|\binom n2+|X|n$ edges of $E_0$ contain $x$.
Adding the possible deletions from $E_1,\ldots,E_r$, we obtain
\begin{align*}
\dd_H(x)-\dd_{H_r}(x)
&\le |X_x|\binom n2+|X|n+\sum_{i=1}^r|E_i|\\
&\le\frac34n^{2.2}+n^{2.2}+4n^{1.2}
\le2n^{2.2}
\end{align*}
for sufficiently large $n$.

As in Lemma~\ref{lem:extreme}, fix any $u\in Q$ and $v\in P$.
Since $\dd_H(\{u,v\})>0$, there exists $w\in P\setminus\{v\}$ such that $\dd_H(\{u,v,w\})>0$.
The degree-sum hypothesis and $\dd_H(\{u,w\})\le\binom n2$ therefore give
\[
\dd_H(\{u,v\})\ge\left(\frac23-\frac\theta2\right)n^2-\binom n2
\qquad(u\in Q,\ v\in P).
\]
For each $u\in Q$, every edge containing $u$ is counted three times in the sum over $v\in P$, since it contains three vertices of $P$. Hence, using $|P|=n$,
\[
\dd_H(u)=\frac13\sum_{v\in P}\dd_H(\{u,v\})
\ge\frac n3\left(\left(\frac23-\frac\theta2\right)n^2-\binom n2\right).
\]
For each $v\in P$, every edge containing $v$ is counted once in the sum over $u\in Q$, since it contains exactly one vertex of $Q$. Thus, using $|Q|=n/3$,
\[
\dd_H(v)=\sum_{u\in Q}\dd_H(\{u,v\})
\ge\frac n3\left(\left(\frac23-\frac\theta2\right)n^2-\binom n2\right).
\]
Since $V(H)=Q\cup P$, these two bounds give
\[
\delta(H)\ge\frac n3\left(\left(\frac23-\frac\theta2\right)n^2-\binom n2\right).
\]
Consequently,
\[
\delta(H_r)\ge\delta(H)-2n^{2.2}
\ge\left(\frac1{18}-\frac\theta6-2n^{-0.8}\right)n^3
>\frac{n^3}{20}
\]
for sufficiently small $\theta$ and sufficiently large $n$.

For $u\in Q$ and $v\in P$ with $\{u,v\}\notin X$, the deleted edges containing $\{u,v\}$ can be bounded by considering pairs of $X$ incident with $u$ or $v$, pairs of $X$ disjoint from $\{u,v\}$, and the previously used supports $E_1,\ldots, E_r$. This gives
\begin{align*}
\dd_H(\{u,v\})-\dd_{H_r}(\{u,v\})
&\le n|X_u|+n|X_v|+|X|+\sum_{i=1}^r|E_i|\\
&\le\left(\frac32+\frac32+1+4\right)n^{1.2}=8n^{1.2}.
\end{align*}
If $\dd_{H_r}(\{u,v,v'\})>0$, neither $\{u,v\}$ nor $\{u,v'\}$ belongs to $X$. Taking $n$ large enough that $16n^{1.2}\le\theta n^2/4$, we obtain
\[
\dd_{H_r}(\{u,v\})+\dd_{H_r}(\{u,v'\})
\ge\left(\frac23-\frac\theta2\right)n^2-16n^{1.2}
\ge\left(\frac23-\frac{3\theta}4\right)n^2.
\]

The deletion of edges in forming $H_r$ may destroy some adjacencies between $Q$ and $P$, whereas Lemma~\ref{lem:fractional} requires all such pairs to be adjacent. To recover this condition, we first enlarge $H_r$ to a stable hypergraph $S$, and then remove the vertices of a small matching covering the exceptional vertices. We will show that in the resulting hypergraph every remaining vertex of $Q$ is adjacent to every remaining vertex of $P$.

We now carry out this plan. Apply Lemma~\ref{lem:stabilization}, with $3\theta/4$ in place of $\theta$, to obtain a stable hypergraph $S$ on the same partition classes. Then $H_r\subseteq S$, $\nu^*(S)=\nu^*(H_r)$, and $\delta(S)\ge\delta(H_r)>n^3/20$. Moreover, property (iv) of that lemma gives
\[
\dd_S(\{u,v\})+\dd_S(\{u,v'\})
\ge\left(\frac23-\frac{3\theta}{4}\right)n^2
\]
for every $u\in Q$ and distinct $v,v'\in P$ with $\dd_S(\{u,v,v'\})>0$. Fix a stable labeling $Q=\{u_1,\ldots,u_{n/3}\}$ and $P=\{v_1,\ldots,v_n\}$, and let
\[
V_1=X_{u_1}\cap P.
\]
We have $|V_1|\le3n^{0.2}/2$. For every $v\in P\setminus V_1$,
\begin{align*}
\dd_{H_r}(\{u_1,v\})
&\ge\dd_H(\{u_1,v\})-8n^{1.2}\\
&\ge\left(\frac23-\frac\theta2\right)n^2-\binom n2-8n^{1.2}
>\frac3{20}n^2.
\end{align*}
Since $S$ is stable, its links satisfy
\[
N_S(u_1)\subseteq N_S(u_2)\subseteq\cdots\subseteq N_S(u_{n/3}).
\]
Thus the bound for $\{u_1,v\}$ also gives, for every $u_i\in Q$ and every $v\in P\setminus V_1$,
\[
\dd_S(\{u_i,v\})\ge\dd_S(\{u_1,v\})\ge\dd_{H_r}(\{u_1,v\})>\frac3{20}n^2.
\]

Using $\delta(S)>n^3/20$, choose greedily a matching $M_1$ in $S$ covering $V_1$, with $m=|M_1|\le|V_1|$. At each step, at most $4|V_1|\le6n^{0.2}$ vertices are forbidden. They exclude at most $6n^{0.2}\binom n2\le3n^{2.2}<n^3/20$ edges containing the next uncovered target vertex, so the construction succeeds. Put
\[
S'=S-V(M_1),\qquad n'=|V(S')\cap P|=n-3m\in3\Z.
\]
Since each edge of $M_1$ meets $Q$ once and $P$ three times, $3|V(S')\cap Q|=n'$.
Fix $u\in V(S')\cap Q$ and $v\in V(S')\cap P$. Since $M_1$ covers $V_1$, we have $v\notin V_1$. The bound established above for every vertex of $Q$ therefore gives $\dd_S(\{u,v\})>3n^2/20$.
An edge containing $\{u,v\}$ contains no other vertex of $Q$, so deleting vertices of $Q$ other than $u$ does not affect this pair degree.
For each of the $3m$ deleted vertices $z\in P$, at most $n$ edges contain $\{u,v,z\}$. Thus deleting $V(M_1)$ removes at most $3mn$ edges containing $\{u,v\}$, and
\[
\dd_{S'}(\{u,v\})\ge\dd_S(\{u,v\})-3mn
>\frac3{20}n^2-3mn>0,
\]
where $m\le3n^{0.2}/2$ and $n$ is sufficiently large.

Next, fix $u\in V(S')\cap Q$ and distinct $v,v'\in V(S')\cap P$ with $\dd_{S'}(\{u,v,v'\})>0$. Since $S'\subseteq S$, we also have $\dd_S(\{u,v,v'\})>0$, so the degree-sum bound for $S$ obtained from Lemma~\ref{lem:stabilization}(iv) applies. Each of the two pair degrees decreases by at most $3mn$, so their sum decreases by at most $6mn$. Moreover, $m\le3n^{0.2}/2$ gives
\[
6mn\le6\cdot\frac32 n^{0.2}\cdot n
=9n^{1.2}\le\frac\theta4 n^2.
\]
Therefore,
\begin{align*}
\dd_{S'}(\{u,v\})+\dd_{S'}(\{u,v'\})
&\ge\dd_S(\{u,v\})+\dd_S(\{u,v'\})-6mn\\
&\ge\left(\frac23-\frac{3\theta}4\right)n^2-6mn\\
&\ge\left(\frac23-\frac{3\theta}4\right)n^2-\frac\theta4 n^2\\
&=\left(\frac23-\theta\right)n^2\\
&\ge\left(\frac23-\theta\right)(n')^2.
\end{align*}
The last inequality uses $n'=n-3m\le n$ and $2/3-\theta>0$.

To verify the edge-existence condition of Lemma~\ref{lem:fractional} for $S'$, we apply Lemma~\ref{lem:density} to the original hypergraph $H$. By the hypothesis of Lemma~\ref{lem:manyfractional}, $H$ is not $\eps$-close to any $H_4(Q,U,W)$ with $P=U\cup W$ and $|U|=|W|/2=n/3$.
Let $Q_1\subseteq V(S')\cap Q$ and $U_1\subseteq V(S')\cap P$ have sizes at least $(1/3-2\sqrt\theta)n'$. We use $2\theta$ in place of $\theta$ in Lemma~\ref{lem:density} to allow for the change from $n'$ to $n$. Since $m\le3n^{0.2}/2$ and $\theta>0$ is fixed, for sufficiently large $n$,
$m\le2(\sqrt2-1)\sqrt\theta\,n$.
Together with $n'=n-3m$, this gives
\begin{align*}
\left(\frac13-2\sqrt\theta\right)n'
&=\left(\frac13-2\sqrt\theta\right)n-(1-6\sqrt\theta)m\\
&\ge\left(\frac13-2\sqrt\theta\right)n-m\\
&\ge\left(\frac13-2\sqrt\theta\right)n-2(\sqrt2-1)\sqrt\theta\,n\\
&=\left(\frac13-2\sqrt{2\theta}\right)n.
\end{align*}
Thus both $Q_1$ and $U_1$ satisfy the size condition of Lemma~\ref{lem:density} with parameter $2\theta$. The other hypotheses also hold for $H$: all degrees $\dd_H(\{u,v\})$ with $u\in Q$ and $v\in P$ are positive, the non-closeness condition is part of the assumption, and $2/3-\theta/2\ge2/3-2\theta$. Applying Lemma~\ref{lem:density} to $H$, with $2\theta$ in place of $\theta$, gives at least $2\theta n^4$ edges $e\in E(H)$ satisfying $|e\cap Q_1|=1$ and $|e\cap U_1|\ge2$.

On the other hand, every edge of $H$ absent from $S'$ either was deleted in forming $H_r$ or meets $V(M_1)$. Thus
\begin{align*}
|E(H)\setminus E(S')|
&\le |E_0|+\sum_{i=1}^r|E_i|+4m n^3\\
&\le\frac12n^{3.2}+4n^{1.2}+6n^{3.2}
<2\theta n^4,
\end{align*}
where $m\le3n^{0.2}/2$ and $n$ is sufficiently large.
At least one of the specified edges therefore remains in $S'$. Lemma~\ref{lem:fractional} gives a perfect fractional matching in $S'$. Assigning weight $1$ to each edge of $M_1$ extends it to a perfect fractional matching in $S$ of size $m+n'/3=n/3$. Consequently,
\[
\nu^*(H_r)=\nu^*(S)=\frac n3.
\]
By Lemma~\ref{lem:support}, $H_r$ has a perfect fractional matching $f_{r+1}$ supported on at most $4n/3\le4n$ edges. Extend $f_{r+1}$ by zero to $E(H)\setminus E(H_r)$.

Its support is disjoint from $E_1,\ldots,E_r$. Pairs in $X$ receive no additional weight. For any pair $\{x,y\}\notin X$, its previous total weight was less than $2$, and
\[
\sum_{\substack{e\in E(H_r)\\\{x,y\}\subseteq e}} f_{r+1}(e)
\le\sum_{\substack{e\in E(H_r)\\x\in e}} f_{r+1}(e)=1.
\]
Thus property (3), as well as (1) and (2), is preserved, completing the induction.
\end{proof}

\Needspace{4\baselineskip}
Randomly rounding the fractional matchings gives an almost regular spanning subgraph with small pair degrees.
\begin{lemma}\label{lem:rounding}
Let $n,H,P,Q,t,f_i,E_i$ be as in Lemma~\ref{lem:manyfractional}, and let $H'$ be the spanning subgraph of $H$ with edge set $\bigcup_{i=1}^tE_i$. Then $H'$ has a spanning subgraph $H''$ such that
\begin{enumerate}
\item $\dd_{H''}(u)=(1+o(1))n^{0.2}$ for every $u\in V(H'')$;
\item $\Delta_2(H'')\le n^{0.1}$.
\end{enumerate}
\end{lemma}
\begin{proof}
Let $H''$ be a spanning subgraph of $H'$ obtained by independently selecting each edge $e\in E(H')$ at random with probability $\sum_{i=1}^t f_i(e)$.
Since $E_1,\ldots,E_t$ are pairwise disjoint and $0\le f_i(e)\le1$, this probability lies in $[0,1]$.
Let
\[
X_e\sim\operatorname{Bern}\left(\sum_{i=1}^t f_i(e)\right)
\]
be the Bernoulli random variable with $X_e=1$ if $e\in E(H'')$ and $X_e=0$ otherwise.
For any $u\in V(H'')$, let $E_u=\{e\in E(H'):u\in e\}$ and $E_u^i=E_u\cap E_i$ for $i\in[t]$.
Since $E_1,\ldots,E_t$ are pairwise disjoint,
\[
\dd_{H''}(u)=\sum_{e\in E_u}X_e
=\sum_{i=1}^t\sum_{e\in E_u^i}X_e.
\]
For $e\in E_i$, we have $\Exp[X_e]=f_i(e)$.
Since $f_1,\ldots,f_t$ are perfect fractional matchings of $H$,
\[
\Exp\bigl[\dd_{H''}(u)\bigr]
=\sum_{i=1}^t\sum_{e\in E_u^i}f_i(e)
=\sum_{i=1}^t1=t.
\]
The variables $X_e$, $e\in E_u$, are independent, so we apply Lemma~\ref{lem:chernoff} with $\mu=t$ and $\eta=n^{0.15}/t$.
Since $t=\lfloor n^{0.2}\rfloor=(1+o(1))n^{0.2}$, we have $0<\eta<1$ for sufficiently large $n$. Moreover,
\[
(1+\eta)t=t+n^{0.15},\qquad
(1-\eta)t=t-n^{0.15},\qquad
\eta^2t=\frac{n^{0.3}}t.
\]
The first inequality in Lemma~\ref{lem:chernoff} gives
\[
\begin{aligned}
\Prob\bigl(\dd_{H''}(u)>t+n^{0.15}\bigr)
&\le\Prob\bigl(\dd_{H''}(u)\ge(1+\eta)t\bigr)\\
&\le\exp\left(-\frac{\eta^2t}{3}\right)
=\exp\left(-\frac{n^{0.3}}{3t}\right).
\end{aligned}
\]
Similarly, the second inequality in Lemma~\ref{lem:chernoff} gives
\[
\begin{aligned}
\Prob\bigl(\dd_{H''}(u)<t-n^{0.15}\bigr)
&\le\Prob\bigl(\dd_{H''}(u)\le(1-\eta)t\bigr)\\
&\le\exp\left(-\frac{\eta^2t}{2}\right)
=\exp\left(-\frac{n^{0.3}}{2t}\right).
\end{aligned}
\]
The event $|\dd_{H''}(u)-t|>n^{0.15}$ occurs exactly when either
$\dd_{H''}(u)>t+n^{0.15}$ or $\dd_{H''}(u)<t-n^{0.15}$.
These two events are disjoint, so adding the preceding bounds yields
\[
\begin{aligned}
\Prob\bigl(|\dd_{H''}(u)-t|>n^{0.15}\bigr)
&=\Prob\bigl(\dd_{H''}(u)>t+n^{0.15}\bigr)\\
&\quad+\Prob\bigl(\dd_{H''}(u)<t-n^{0.15}\bigr)\\
&\le\exp\left(-\frac{n^{0.3}}{3t}\right)
+\exp\left(-\frac{n^{0.3}}{2t}\right)\\
&\le2\exp\left(-\frac{n^{0.3}}{3t}\right)\\
&\le2\exp\left(-\frac{n^{0.1}}3\right).
\end{aligned}
\]
Here $\exp(-n^{0.3}/(2t))\le\exp(-n^{0.3}/(3t))$, and the last inequality uses $t\le n^{0.2}$.
Taking a union bound over all $4n/3$ vertices gives a failure probability at most
$\frac{8n}{3}\exp(-n^{0.1}/3)=o(1)$.
Since $t\pm n^{0.15}=(1+o(1))n^{0.2}$, property (1) holds with probability $1-o(1)$.

For any distinct $u,v\in V(H'')$, we have
\[
\dd_{H''}(\{u,v\})
=\sum_{e\in E_u\cap E_v}X_e
=\sum_{i=1}^t\sum_{e\in E_u^i\cap E_v^i}X_e,
\]
and
\[
\mu_{u,v}:=\Exp\bigl[\dd_{H''}(\{u,v\})\bigr]
=\sum_{i=1}^t\sum_{e\in E_u^i\cap E_v^i}f_i(e)\le3.
\]
The last inequality is property (3) of Lemma~\ref{lem:manyfractional}.
If $\mu_{u,v}=0$, then $\dd_{H''}(\{u,v\})=0$ with probability $1$.
Otherwise, apply Lemma~\ref{lem:chernoff} with $\eta=n^{0.1}/\mu_{u,v}-1\ge1$ to obtain, for sufficiently large $n$,
\[
\Prob\bigl(\dd_{H''}(\{u,v\})>n^{0.1}\bigr)
\le\exp\left(-\frac{n^{0.1}-\mu_{u,v}}3\right)
\le\exp\left(-\frac{n^{0.1}-3}3\right)
=\exp\bigl(-\Omega(n^{0.1})\bigr).
\]
Taking a union bound over all $\binom{4n/3}{2}$ pairs of distinct vertices gives a failure probability at most
\[
\binom{4n/3}{2}\exp\left(-\frac{n^{0.1}-3}3\right)=o(1).
\]
Thus $\Delta_2(H'')\le n^{0.1}$ with probability $1-o(1)$.
Therefore, with probability $1-o(1)$, $H''$ satisfies (1) and (2).
\end{proof}

We use the following edge-cover theorem of Pippenger \cite{r30}. An edge cover is a family of edges whose union is the whole vertex set.
\begin{lemma}[Pippenger and Spencer, 1989]\label{lem:cover}
For every integer $k\ge2$ and reals $r\ge1$ and $a>0$, there exist $\tau=\tau(k,r,a)>0$ and $d_0=d_0(k,r,a)>0$ such that the following holds for every positive integer $N$ and every real $D\ge d_0$. Let $H$ be a $k$-uniform hypergraph on $N$ vertices, all of positive degree, satisfying:
\begin{enumerate}
\item all but at most $\tau N$ vertices $x$ satisfy $(1-\tau)D\le\dd_H(x)\le(1+\tau)D$;
\item $\dd_H(x)<rD$ for every vertex $x$;
\item $\dd_H(\{x,y\})<\tau D$ for any two distinct vertices $x,y$.
\end{enumerate}
Then $H$ has an edge cover of size at most $(1+a)N/k$.
\end{lemma}

\Needspace{6\baselineskip}
We can now obtain an almost perfect matching in the non-extremal case.
\begin{lemma}\label{lem:almost}
Let $\sigma>0$ and $0<\theta\ll\eps\ll1$, and let $n\in3\N$ be sufficiently large in terms of $\sigma$, $\theta$, and $\eps$. Let $H$ be a $(1,3)$-partite $4$-graph with partition classes $Q,P$ such that $3|Q|=|P|=n$ and
\[
\dd_H(\{u,v\})+\dd_H(\{u,v'\})\ge\left(\frac23-\frac\theta2\right)n^2
\]
for any $u\in Q$ and distinct $v,v'\in P$ with $\dd_H(\{u,v,v'\})>0$. Suppose that $\dd_H(\{u,v\})>0$ for every $u\in Q$ and $v\in P$. If $H$ is not $\eps$-close to any $H_4(Q,U,W)$ with $P=U\cup W$ and $|U|=|W|/2=n/3$, then $H$ has a matching covering all but at most $\sigma n$ vertices.
\end{lemma}
\begin{proof}
By Lemmas~\ref{lem:manyfractional} and~\ref{lem:rounding}, there is a spanning subgraph $H''$ of $H$ such that $\dd_{H''}(u)=(1+o(1))n^{0.2}$ for every vertex $u$, and $\Delta_2(H'')\le n^{0.1}$. Choose $0<a\ll\sigma$ with $4a\le\sigma$. Apply Lemma~\ref{lem:cover} with $k=4$, $r=2$, $N=4n/3$, and $D=n^{0.2}$. For sufficiently large $n$, we have $D\ge d_0$, all vertices have positive degrees, every vertex $u$ satisfies $(1-\tau)D\le\dd_{H''}(u)\le(1+\tau)D$ and $\dd_{H''}(u)<2D$, and $\Delta_2(H'')\le n^{0.1}<\tau D$. Thus all the hypotheses of Lemma~\ref{lem:cover} are satisfied, and $H''$ has an edge cover $\mathcal C$ of size at most $(1+a)n/3$.

Let $M$ be a maximal matching contained in $\mathcal C$. Every edge of $\mathcal C\setminus M$ meets $V(M)$ and therefore covers at most three vertices outside $V(M)$. Hence
\[
\frac{4n}{3}=\left|\bigcup_{e\in\mathcal C}e\right|
\le4|M|+3(|\mathcal C|-|M|)=|M|+3|\mathcal C|.
\]
Therefore
\[
|M|\ge\frac{4n}{3}-3|\mathcal C|
\ge\frac{4n}{3}-(1+a)n=\frac{(1-3a)n}{3}.
\]
The number of uncovered vertices is at most $4n/3-4(1-3a)n/3=4an\le\sigma n$.
\end{proof}

\section{Proof of Theorem \ref{thm:main}}
Let $0<a\ll\sigma\ll\rho'\ll\rho\ll\theta\ll\eps\ll\lambda$, and let $H=H_{1,3}(\F)$. By Observation~\ref{obs:equivalence}, $H$ satisfies the cross-pair positivity and degree-sum hypotheses of Theorem~\ref{thm:auxiliary}. By Lemma~\ref{lem:extreme}, we may assume that $H$ is not $\eps$-close to any $H_4(Q,U,W)$ with $P=U\cup W$ and $|U|=|W|/2=n/3$. Choose a fixed sufficiently small $\alpha<1/6$, with $\rho\ll\alpha$. Since
\[
\left(\frac23n^2-\frac83n+2\right)-\left(\frac12+\alpha\right)n^2
=\left(\frac16-\alpha\right)n^2-\frac83n+2>0
\]
for sufficiently large $n$, Lemma~\ref{lem:absorbing} applies. We obtain a matching $M'$ with $|M'|<\rho n$ such that, for every balanced set $S\subseteq V(H)\setminus V(M')$ with $|S|<\rho'n$, the induced subgraph $H[S\cup V(M')]$ has a perfect matching.

Let $m=|M'|$, let $H_1=H-V(M')$, and put $Q'=V(H_1)\cap Q$, $P'=V(H_1)\cap P$ and $n'=|P'|=n-3m\ge(1-3\rho)n$. Since each edge of $M'$ removes one vertex of $Q$ and three of $P$, we have $3|Q'|=n'\in3\Z$. We first verify that $H_1$ is not $\eps/2$-close to any $H_4(Q',U',W')$ with $P'=U'\cup W'$ and $|U'|=|W'|/2=n'/3$. Otherwise, extend this partition to $P=U\cup W$ by assigning $m$ of the removed vertices of $P$ to $U'$ and the other $2m$ to $W'$. Then $|U|=n/3$ and $|W|=2n/3$, so $H_4(Q,U,W)$ is a balanced template on the original vertex set. A missing edge of the extended template either lies entirely in $V(H_1)$ or meets one of the $4m$ removed vertices. Each such vertex belongs to at most $n^3$ template edges, so the resulting template on $V(H)$ has fewer than
\[
\frac\eps2(n')^4+4mn^3
\le\left(\frac\eps2+4\rho\right)n^4<\eps n^4
\]
missing edges in $H$, a contradiction.

As in the proof of Lemma~\ref{lem:extreme}, the original degree-sum condition and positivity of cross-pair degrees give $\dd_H(\{u,v\})>3n^2/20$ for every $u\in Q$ and $v\in P$. For a remaining cross-pair, only the $3m$ removed vertices of $P$ can lie in an incident edge, and each excludes at most $n$ edges. Thus deleting $V(M')$ removes at most $3mn$ such edges. Taking $3\rho<3/20-1/7=1/140$, we obtain
\[
\dd_{H_1}(\{u,v\})>\left(\frac3{20}-3\rho\right)n^2>\frac17(n')^2>0
\]
for every $u\in V(H_1)\cap Q$ and $v\in V(H_1)\cap P$. Choose $6\rho\le\theta/4$ and take $n$ large enough that $8/(3n)\le\theta/4$. For any $u\in V(H_1)\cap Q$ and distinct $v,v'\in V(H_1)\cap P$ with $\dd_{H_1}(\{u,v,v'\})>0$, we also have
\begin{align*}
\dd_{H_1}(\{u,v\})+\dd_{H_1}(\{u,v'\})
&>\frac23n^2-\frac83n+2-6\rho n^2\\
&\ge\left(\frac23-\frac\theta2\right)n^2
\ge\left(\frac23-\frac\theta2\right)(n')^2.
\end{align*}

By Lemma~\ref{lem:almost}, applied with $\eps/2$ in place of $\eps$, $H_1$ has a matching $M_1$ covering all but at most $\sigma n'\le\sigma n$ vertices. The uncovered set $S=V(H_1)\setminus V(M_1)$ satisfies $3|S\cap Q|=|S\cap P|$, since $H_1$ is balanced and each edge of $M_1$ meets the two classes in the ratio $1:3$. Moreover, $S\cap V(M')=\emptyset$ and $|S|\le\sigma n'\le\sigma n<\rho'n$. Thus the absorbing property applies and gives a perfect matching $M_2$ in $H[S\cup V(M')]$. Thus $M_1\cup M_2$ is a perfect matching in $H$. Observation~\ref{obs:equivalence} yields a rainbow perfect matching for $\F$.\qed

\section*{Declaration of Generative AI and AI-Assisted Technologies}

All mathematical results and proofs in this paper are our own. OpenAI's ChatGPT was used to assist with language polishing, presentation, and checking the clarity and consistency of mathematical arguments. The authors have reviewed the manuscript and take full responsibility for its content.

\end{document}